\documentclass[11pt,letterpaper,reqno]{amsart}
\usepackage[T1]{fontenc}
\usepackage{lmodern}
\usepackage[margin=1.15in]{geometry}
\usepackage{amsmath,amssymb,amsthm,mathtools,mathrsfs}
\usepackage{microtype,needspace}
\usepackage{xcolor}
\usepackage[hidelinks,breaklinks=true]{hyperref}
\usepackage{bookmark}
\numberwithin{equation}{section}
\newtheorem{theorem}{Theorem}[section]
\newtheorem{proposition}[theorem]{Proposition}
\newtheorem{lemma}[theorem]{Lemma}
\newtheorem{corollary}[theorem]{Corollary}
\newtheorem*{corollary*}{Corollary}

\theoremstyle{definition}
\newtheorem{definition}[theorem]{Definition}
\theoremstyle{remark}
\newtheorem{remark}[theorem]{Remark}
\newtheorem*{remark*}{Remark}

\usepackage{tikz}
\usepackage{graphicx}
\usetikzlibrary{arrows.meta,calc}

\usepackage{adjustbox}

\author{Dacheng Fan}
\address{School of Mathematical Sciences, Capital Normal University, Beijing 100048, China}
\email{2240502123@cnu.edu.cn}

\author{Xianzhe Li}
\address{Department of Mathematics, University of California, Berkeley, CA 94720, USA} 
 \email{xianzhe@berkeley.edu}

\author{Qi Zhou}
\address{
Chern Institute of Mathematics and LPMC, Nankai University, Tianjin 300071, China
}
\email{qizhou@nankai.edu.cn}

\newcommand{\T}{\mathbb T}
\newcommand{\R}{\mathbb R}
\newcommand{\C}{\mathbb C}
\newcommand{\Z}{\mathbb Z}
\newcommand{\Q}{\mathbb Q}
\newcommand{\N}{\mathbb N}
\newcommand{\I}{\mathbf I}
\newcommand{\SL}{\mathrm{SL}}
\newcommand{\PSL}{\mathrm{PSL}}
\newcommand{\SO}{\mathrm{SO}}
\newcommand{\norm}[1]{\left\lVert#1\right\rVert}
\newcommand{\tnorm}[1]{\left\vert\mkern-1.5mu\left\vert\mkern-1.5mu\left\vert #1
\right\vert\mkern-1.5mu\right\vert\mkern-1.5mu\right\vert}

\newcommand{\distT}[1]{\left\lVert#1\right\rVert_{\T}}
\newcommand{\ee}{\mathrm e}
\newcommand{\eh}{\ee}
\newcommand{\ii}{\mathrm i}
\newcommand{\dd}{\,\mathrm d}
\newcommand{\dif}{\mathrm{d}}
\DeclareMathOperator{\tr}{tr}

\DeclareMathOperator{\Ran}{Ran}

\DeclareMathOperator{\dist}{dist}
\hypersetup{pdftitle={Sharp arithmetic phase transitions in the supercritical Type I regime}}
\title[Sharp arithmetic phase transitions in the Type I regime]{Dynamical Rigidity and Sharp Arithmetic Phase Transitions
for Type~I Quasiperiodic Schr\"odinger Operators}
\date{}
\begin{document}

\begin{abstract}
    We prove a sharp arithmetic phase transition for analytic one-frequency quasiperiodic Schr\"odinger operators in the supercritical Type I regime, without reflection symmetry assumptions. For Diophantine frequencies and every phase $ \theta $, we obtain purely singular continuous spectrum on
\[
 \mathcal S_\theta=
 \{E\in\Sigma_{v,\alpha}^{1,+}:
       0<L(E)<\delta(\alpha,\theta-\sigma_E)\}
\]
    and Anderson localization on
\[
 \mathcal A_\theta=
 \{E\in\Sigma_{v,\alpha}^{1,+}:
       \delta(\alpha,\theta-\sigma_E)<L(E)\}.
\]
    Here $ \sigma_E $ is an intrinsic, energy-dependent phase offset determined by the dual center dynamics \cite{GJ}. We also prove that spectral gaps accumulating at a supercritical Type~I energy $E$ decay exponentially in their labels at the exact rate $ L(E) $.

    The proof uses two rigidity principles for analytic center cocycles: an arithmetic constraint on rotation numbers under $ L^2 $ conjugacy, and a criterion that forces analytic reducibility from a distributional Bloch solution with sufficiently weak phase resonance.
    Sharp quantitative almost reducibility connects these principles to the spectral transition and gap asymptotics.
\end{abstract}
\maketitle

\section{Introduction}
\label{sec:introduction}
Positive Lyapunov exponents alone do not imply Anderson
localization (pure point spectrum with exponentially
decaying eigenfunctions) for a quasiperiodic Schr\"odinger operator.
Arithmetic resonances can compete with exponential growth and
produce singular continuous spectrum.
A basic problem in spectral theory is to understand
how this competition depends on the frequency and the phase.
We consider
\begin{equation}\label{eq:intro-operator}
 (H_{v,\alpha,\theta}u)_n
 =u_{n+1}+u_{n-1}+v(\theta+n\alpha)u_n,
 \qquad n\in\Z,
\end{equation}
where $v\in C^\omega(\T,\R)$, $\alpha\in\R\setminus\Q$, and
$\theta\in\T=\R/\Z$. Denote by $\Sigma_{v,\alpha}$ the
phase-independent spectrum and by $L(E)$ the Lyapunov exponent.

The almost Mathieu operator, given by $v(x)=2\lambda\cos2\pi x$,
arises in the tight-binding model of lattice electrons in a uniform
magnetic field \cite{Hofstadter}.
It is also a basic model of localization in quasiperiodic media
\cite{AubryAndre}.
For this model, the dependence of the spectral type on the arithmetic
of the frequency and the phase can be studied in detail.
For the arithmetic conjectures, we refer to \cite{JArithmetic}.
Nonperturbative localization was proved in \cite{J99}.
Sharp frequency and phase transitions were established in
\cite{AYZTransition,AJZTransitionLine,JLFrequency,JLPhase,JYInterface}.
Further results concern the universal hierarchical structure of
eigenfunctions \cite{JLFrequency,JLPhase} and the distribution and interaction of resonances
\cite{LiuResonanceDistribution,HeWangAlternating,HeWangYouCumulative,JitomirskayaLiuComplete}.
We also refer to \cite{LiuCompletelyResonant,LiuSmallDenominators,LiuDoubledGordon}
for localization and doubled thresholds at completely resonant phases.
How much of this arithmetic description remains true for general
analytic potentials?

We measure the strength of exponential frequency and phase
resonances, respectively, by
\[
 \beta(\alpha)
 =\limsup_{n\to\infty}\frac{\ln q_{n+1}}{q_n},
 \qquad
 \delta(\alpha,\vartheta)
 =\limsup_{|m|\to\infty}
 \frac{-\ln\|2\vartheta-m\alpha\|_\T}{|m|},
\]
where $q_n$ are the continued-fraction denominators of $\alpha$.

For Diophantine frequencies, Jitomirskaya and Liu \cite{JLPhase} identified the spectral type of the supercritical almost Mathieu operator both above and below the threshold $\delta(\alpha,\theta)=\ln|\lambda|$.
Notice that $\ln|\lambda|$ is precisely the Lyapunov exponent on the
spectrum. For a general analytic potential, what arithmetic quantity
should be compared with $L(E)$?

Frequency resonances produce approximate repetitions of the sampled
potential for any sufficiently regular $v$. If $v$ is even, the phase
resonance $2\theta-m\alpha\approx0$ produces an approximate reflection.
Jitomirskaya and Simon \cite{JitomirskayaSimon} used this observation
to exclude eigenvalues. See \cite[Theorem~4.2]{JLPhase} for a sharp
version of the argument.
In localization proofs the same symmetry allows one to control
double resonances by arithmetic conditions on the phase
\cite{JLPhase,HanSchlag,GYZEven,CaoShiZhangEven}.

For general analytic potentials with positive Lyapunov exponents,
Bourgain and Goldstein \cite{BourgainGoldstein} proved
nonperturbative localization for a fixed phase and almost every frequency.
For a fixed Diophantine frequency, localization for almost every
phase is known for smooth cosine-type potentials
\cite{Sinai,FormanVandenBoom,CaoShiZhang}.
Without symmetry, an arithmetic return for a prescribed phase need not
produce a spectral resonance. The resonant phases may depend on the energy
\cite[Section~1.3.1]{CaoShiZhang}.
An almost-everywhere localization theorem need not identify this
dependence or give an arithmetic description for the exceptional phases.

Building on \cite{GJYZ}, Ge and Jitomirskaya \cite{GJ} constructed
the intrinsic dual center. They used it to prove the sharp frequency
transition for general analytic Type~I operators.
In the supercritical Type~I regime, the center is two-dimensional
and projectively real, even for potentials without reflection symmetry.
In this paper we establish the corresponding phase transition.
We also obtain the exact exponential asymptotics of the spectral gaps.

\subsection{Main results}

Recall that the Aubry dual operator of \eqref{eq:intro-operator} is
\begin{equation}\label{long-range}
     (L_{v,\alpha,x}u)_n
 =\sum_{k\in\Z}\widehat v_k u_{n+k}
   +2\cos 2\pi(x+n\alpha)u_n.
\end{equation}
For a trigonometric polynomial $v$ of degree $d$, the dual eigenvalue
equation defines a $2d$-dimensional transfer cocycle $(\alpha,L^{E,d})$.
At a supercritical Type~I spectral energy, quantitative global theory
\cite{GJYZ,GJYPuig} gives the analytic invariant partially hyperbolic splitting
\[
 \T\times\C^{2d}
 =\mathcal E_E^s\oplus\mathcal E_E^c\oplus\mathcal E_E^u,
 \qquad
 \dim\mathcal E_E^c=2.
\]
By the Oka-Grauert principle \cite{Forstneric2017}, we can take an
analytic trivialization $U_E(x)$ of the center bundle $\mathcal E_E^c$.
We then define the induced cocycle $M_E$ by
$ L^{E,d}U_E(x)=U_E(x+\alpha)M_E(x).$

For a general analytic potential, the dual operator may have infinite
range. Ge and Jitomirskaya \cite{GJ} construct compatible analytic
center frames for the trigonometric approximations of $v$.
The corresponding center cocycles converge, and the limit defines
the intrinsic dual center.
In suitable analytic coordinates, this center has the
projectively real form
\[
 M_E(x)=\ee^{2\pi\ii\rho^E(x)}\widehat C_E(x),
 \qquad
 \rho^E\in C^\omega(\T,\R),\quad
 \widehat C_E\in C^\omega(\T,\SL(2,\R)).
\]
We denote by $\Sigma_{v,\alpha}^{1,+}$ the set of spectral energies
with $L(E)>0$ at which the complexified Lyapunov exponent has right
derivative $2\pi$ at zero \cite{AvilaGlobal,GJ}.
See Section~\ref{type1} for the definition of Type~I energies.
For $E\in\Sigma_{v,\alpha}^{1,+}$, the cocycle $(\alpha,\widehat C_E)$
has maximal subcritical radius $\frac{L(E)}{2\pi}$. In particular,
\[
 L\bigl(\alpha,\widehat C_E(\cdot+\ii y)\bigr)=0,
 \qquad |y|<\frac{L(E)}{2\pi}.
\]
Define the \emph{symmetry offset} by
\[
 \sigma_E:=\int_\T\rho^E(x)\,\dd x.
\]
For Diophantine $\alpha$, one can remove the zero-mean part of $\rho^E$
by an analytic scalar change of coordinates. This leaves a constant
factor $\ee^{2\pi\ii\sigma_E}$.
The Bloch phase for the real center is therefore
$\theta-\sigma_E$.
If we change the $1$-periodic analytic center frame, $\sigma_E$
changes by an element of $\tfrac12(\alpha\Z+\Z)$. Thus
$\delta(\alpha,\theta-\sigma_E)$ is independent of this choice.
We denote by $\mathrm{DC}_1$ the set of Diophantine frequencies.
In particular, $\beta(\alpha)=0$ for any such frequency.
For the precise definitions, see Section~\ref{sec:common}.

The following theorem answers the above question in the
supercritical Type~I regime.

\begin{theorem}[Sharp arithmetic universality in phase]\label{thm:phase-drift}
Let $\alpha\in\mathrm{DC}_1$, $v\in C^\omega(\T,\R)$, and
$\theta\in\T$. Then $H_{v,\alpha,\theta}$ has purely singular
continuous spectrum on
\[
 \mathcal S_\theta=
 \{E\in\Sigma_{v,\alpha}^{1,+}:
       0<L(E)<\delta(\alpha,\theta-\sigma_E)\}
\]
and pure point spectrum with exponentially decaying eigenfunctions on
\[
 \mathcal A_\theta=
 \{E\in\Sigma_{v,\alpha}^{1,+}:
       \delta(\alpha,\theta-\sigma_E)<L(E)\}.
\]
\end{theorem}

Theorem~\ref{thm:phase-drift} establishes the sharp arithmetic
phase transition in the supercritical Type~I regime without
assuming evenness. Notice that in both cases the arithmetic condition
is on $\theta-\sigma_E$ rather than $\theta$.

To exclude eigenvalues, Jitomirskaya and Simon \cite{JitomirskayaSimon}
and later Jitomirskaya and Liu \cite[Theorem~4.2]{JLPhase}
used the evenness of the potential.
For localization, the problem of finding an arithmetic condition
on the phase without evenness was discussed in
\cite{HanSchlag,CaoShiZhang}.
In particular, it was asked in \cite[Section~1.3.1]{CaoShiZhang}
whether one can expect
``an explicitly arithmetic relation of the bad set of phases
with the frequency.''
Ge and Jitomirskaya \cite{GJ} proved localization above
the frequency threshold for arbitrary irrational frequencies
and almost every phase.
For Diophantine frequencies, our theorem gives a sharp criterion
for each prescribed phase.

Both assertions follow from rigidity of the dual center dynamics.
This gives a different proof even for symmetric potentials.
For the supercritical almost Mathieu operator, every spectral
energy is Type~I, with $\sigma_E=0$ and
$L(E)=\ln|\lambda|$.
We therefore recover the sharp phase transition of
Jitomirskaya and Liu \cite{JLPhase}.

\begin{corollary}
Let $\alpha\in\mathrm{DC}_1$, $\theta\in\T$, and $\lambda\in\R$.
The almost Mathieu operator has purely singular continuous spectrum
if $1<|\lambda|<\ee^{\delta(\alpha,\theta)}$, and Anderson
localization if $|\lambda|>\ee^{\delta(\alpha,\theta)}$.
\end{corollary}

Appendix~\ref{app:phase-drift} gives an explicit example of the phase transition for a non-even Type~I potential.
More generally, for every even potential one can still take $\sigma_E=0$
\cite[Remark~7.3]{GJ}. The following corollary strengthens the
localization result of \cite{HanSchlag} by allowing every phase
with $\delta(\alpha,\theta)=0$.

\begin{corollary}
Let $\alpha\in\mathrm{DC}_1$, let $v\in C^\omega(\T,\R)$ be even,
and let $\theta\in\T$ satisfy $\delta(\alpha,\theta)=0$.
Then $H_{v,\alpha,\theta}$ has Anderson localization on
$\Sigma_{v,\alpha}^{1,+}$.
\end{corollary}

Universality also extends to spectral gap asymptotics.
For the almost Mathieu operator with coupling $|\lambda|>1$
and Diophantine frequency, the gaps $G_k$ satisfy
\[
\lim_{|k|\to\infty}
\frac{-\ln|G_k|}{|k|}
=\ln|\lambda|=L,
\]
where $L$ is the Lyapunov exponent
\cite[Theorem~1.1]{LYZZ}\cite[Theorem~1.1]{GYZ}.
When the third author announced this result around 2017,
R.~Krikorian asked whether the equality between the gap
decay rate and the Lyapunov exponent is specific to the
almost Mathieu operator or reflects a universal law.
The following theorem answers this question in the supercritical
Type~I regime. In general, $L(E)$ depends on the energy.
For gaps accumulating at $E$, the exact exponential decay rate
is $L(E)$.
Let $N_{v,\alpha}$ denote the integrated density of states.
We label each bounded open spectral gap
$G_k=(E_k^-,E_k^+)$ by
$N_{v,\alpha}|_{G_k}\equiv k\alpha\pmod{\Z}.$

\begin{theorem}\label{thm:gap-decay}
Let $\alpha\in\mathrm{DC}_1$ and $v\in C^\omega(\T,\R)$.
Every energy $E_k\in\Sigma_{v,\alpha}^{1,+}$ satisfying
$N_{v,\alpha}(E_k)\equiv k\alpha\pmod\Z$ with $k\in\Z\setminus\{0\}$
is an endpoint of an open spectral gap $G_k$.
Moreover, if $|k_j|\to\infty$ and
$E_{k_j}\to E\in\Sigma_{v,\alpha}^{1,+}$, then
\[
 \lim_{j\to\infty}-\frac{\ln|G_{k_j}|}{|k_j|}=L(E).
\]
\end{theorem}

By Theorems~\ref{thm:phase-drift} and~\ref{thm:gap-decay},
$L(E)$ is both the arithmetic phase threshold and the exponential
decay rate of gaps accumulating at $E$.
For even potentials we can take the phase shift $\sigma_E$ to be zero.
In Appendix~\ref{app:phase-drift} we give an example for which this
is possible for at most countably many supercritical spectral energies.

\subsection{Dynamical rigidity of the center dynamics}
\label{subsec:new-ingredients}
We study the rigidity of the dual center dynamics in the presence
of weak Bloch solutions. An eigenfunction gives an $L^2$ Bloch solution.
A polynomially bounded generalized eigenfunction gives a distributional
Bloch solution.

\subsubsection{Arithmetic rigidity under $L^2$ conjugacy.}
Let $\rho(\alpha,A)$ denote the
fibered rotation number of an analytic $\SL(2,\R)$ cocycle homotopic
to the identity, and let $R_\psi$ be the rotation through angle $2\pi\psi$.
A $1$-periodic continuous conjugacy preserves the rotation number
modulo $\alpha\Z+\Z$ \cite{krikorian2004}.
In general one cannot define the degree of an $L^2$ conjugacy.
If $\beta(\alpha)=0$, we prove that the same conclusion holds for
an $L^2$ conjugacy to a constant rotation.

\begin{theorem}\label{thm:main}
Suppose $\beta(\alpha)=0$ and
$A\in C^\omega(\T,\SL(2,\R))$ is homotopic to the identity.
If there exists $B\in L^2(\T,\SL(2,\R))$ such that
\begin{equation}\label{eq:main-conj}
 B(x+\alpha)^{-1}A(x)B(x)=R_\psi
 \quad\text{for almost every }x\in\T,
\end{equation}
then
\begin{equation}\label{eq:main-label}
 \rho(\alpha,A)-\psi\in\alpha\Z+\Z.
\end{equation}
\end{theorem}

In Theorem~\ref{thm:main} we do not claim any better regularity
of the conjugacy. In the scalar case the arithmetic relation follows
by taking Fourier coefficients. Indeed, if
\[
b(x+\alpha)=e^{2\pi i(\varphi-\psi)}b(x),\qquad
0\ne b\in L^2(\T),
\]
then $b(x)=ce^{2\pi ikx}$ almost everywhere and hence
$\varphi-\psi\in\alpha\Z+\Z$.
Theorem~\ref{thm:main} is a noncommutative analogue of this
constraint. We impose no arithmetic condition on $\psi$.

\subsubsection{Distributional rigidity
of Bloch waves}

Our second rigidity result places the arithmetic condition on
the multiplier of a weak solution.
\begingroup
We obtain the following theorem from the quantization criteria
(Proposition~\ref{prop:distributional-quantization}) and quantitative
almost reducibility.
\endgroup

\begin{theorem}
    \label{thm:distributional-rigidity}
    Let $ \alpha\in\mathrm{DC}_1 $ and $ A\in C^\omega_h(\T,\SL(2,\R)) $ be subcritical with subcritical radius $h$. Suppose that, for some $ \psi\in\T $, there exists $ 0\neq\mathbf u\in\mathcal D'(\T,\C^2) $ satisfying
\[
A(x)\mathbf u(x)=\ee^{2\pi\ii\psi}\mathbf u(x+\alpha)
\]
    in the sense of distributions. If $ \delta(\alpha,\psi)<2\pi h, $ then $ (\alpha,A) $ is $ C^\omega $-reducible to a constant, and $ \mathbf u\in C^\omega_r(\T,\C^2) $ for every $ 0<2\pi r<2\pi h-\delta(\alpha,\psi) $.
    Moreover, $ 2\rho(\alpha,A)\in\{\pm2\psi\}+\alpha\Z+\Z $, and hence
\(
\delta\bigl(\alpha,\rho(\alpha,A)\bigr)
=\delta(\alpha,\psi).
\)
\end{theorem}

In Theorem~\ref{thm:main} we start with a square-integrable conjugacy
to a rotation. Here we only have a distributional Bloch solution.
The multiplier is given by the equation. Without symmetry, however,
its relation to the rotation number is not known a priori.
This is why we put the arithmetic condition on the multiplier.

\begingroup
The two rigidity results give a local quantization law in terms of the integrated density of states. Write
\[
 \Gamma_\alpha=\alpha\Z+\Z,\qquad
 \Lambda_\alpha=\left\{0,\tfrac12,\tfrac\alpha2,\tfrac{\alpha+1}2\right\},
 \qquad r(E)=\frac{1-N(E)}2.
\]

\begin{theorem}\label{thm:ids-quantization}
    Let $ \alpha\in\mathrm{DC}_1 $, $ v\in C^\omega(\T,\R) $ and $ E_0\in\Sigma_{v,\alpha}^{1,+} $. On a sufficiently small open interval $ \mathrm I $ about $ E_0 $, fix a $1$-periodic center frame and a projectively real decomposition, both analytic in $E$. Write $ \Sigma_{\mathrm I}=\mathrm I\cap\Sigma_{v,\alpha}^{1,+} $.
    For $ \varphi\in\T $, set
\[
 \mathcal Q_\varphi=
 \left\{E\in\Sigma_{\mathrm I}:
 \varphi-\sigma_E\in\{\pm r(E)\}+\Gamma_\alpha\right\}
\]
    and
\[
 \mathcal R_\varphi=\mathcal Q_\varphi\cup
 \left\{E\in\Sigma_{\mathrm I}:
 \limsup_{|k|\to\infty}
 \frac{-\ln\displaystyle\min_{\pm}
 \distT{\varphi-\sigma_E\pm r(E)-k\alpha}}{|k|}=\infty\right\}.
\]
    There exists $ \tau(\mathrm I)\in\Lambda_\alpha $, independent of $E$ and $ \theta $, such that the following hold for every $ \theta\in\T $.
    \begin{enumerate}
        \item Every spectral measure $ \mu_\theta $ of $ H_{v,\alpha,\theta} $ satisfies
\[
 \mu_\theta\bigl(\Sigma_{\mathrm I}\setminus
 \mathcal R_{\theta+\tau(\mathrm I)}\bigr)=0.
\]
        \item The eigenvalues satisfy
\[
 \sigma_{\mathrm p}(H_{v,\alpha,\theta})\cap\Sigma_{\mathrm I}
 \subseteq\mathcal Q_{\theta+\tau(\mathrm I)}.
\]
        On the localization set the inclusion becomes an equality.
\begin{equation}\label{eq:ids-localized-quantization}
 \sigma_{\mathrm p}(H_{v,\alpha,\theta})\cap\mathrm I\cap\mathcal A_\theta
 =\mathcal Q_{\theta+\tau(\mathrm I)}\cap\mathcal A_\theta.
\end{equation}
    \end{enumerate}
\end{theorem}
This partially answers a question posed by Jiangong You to the second author in 2025.
To interpret part~(2), fix $ E\in\Sigma_{\mathrm I} $ and write
\[
 \theta_\pm(E)=\sigma_E+\tau(\mathrm I)\pm r(E).
\]
The shift $ \tau(\mathrm I) $ may depend on the frame.
It is the same for both branches and all energies in $ \mathrm I $.Since $ 2\tau(\mathrm I)\in\Gamma_\alpha $,
both branches have resonance exponent $ \delta(\alpha,r(E)) $ after subtracting $ \sigma_E $.
Thus if $ \delta(\alpha,r(E))<L(E) $, by part~(2) we get
\[
 \{\theta\in\T:E\in\sigma_{\mathrm p}(H_{v,\alpha,\theta})\}
 =\bigl(\theta_+(E)+\alpha\Z\bigr)\cup
  \bigl(\theta_-(E)+\alpha\Z\bigr).
\]
The two orbits coincide if and only if $ N(E)\in\Gamma_\alpha $.
For $ 0<N(E)<1 $, by Theorem~\ref{thm:gap-decay} and gap labelling,
this is equivalent to saying that $E$ is an endpoint of a bounded open spectral gap.

\subsection{Beyond Type~I: distributional rigidity in higher dimensions}

In October 2026, after the first version of this work,
R.~Krikorian asked whether the rigidity in
Theorem~\ref{thm:distributional-rigidity} extends to higher dimensions.
The answer is affirmative. This part of the argument requires neither
a two-dimensional center nor a nonresonance condition on the eigenvalues
of the reduced constant.

Put
\[
 \Sigma_{v,\alpha}^{+}
 =\{E\in\Sigma_{v,\alpha}:L(E)>0\},
\]
and let $\nu=\dd N_{v,\alpha}$ denote the density of states
measure. For $E\in\Sigma_{v,\alpha}^{+}$, let $\kappa(E)$
denote the acceleration at zero, so that
\[
 L_\varepsilon(E)
 =L(E)+2\pi\kappa(E)\varepsilon
\]
for all sufficiently small $\varepsilon>0$.
By \cite{GJ}, the dual equation admits an
intrinsic analytic center cocycle $(\alpha,M_E)$ of dimension
$m=2\kappa(E)$.
We say that $(\alpha,M_E)$ is analytically reducible if
there exist
$B_E\in C^\omega(2\T,\mathrm{GL}(m,\C))$
and a constant $C_E\in\mathrm{GL}(m,\C)$ such that
\begin{equation}\label{eq:ae-center-reducibility}
 B_E(x+\alpha)^{-1}M_E(x)B_E(x)=C_E.
\end{equation}

\begin{theorem}\label{thm:ae-localization}
Let $\alpha\in\mathrm{DC}_1$ and $v\in C^\omega(\T,\R)$.
Suppose that the intrinsic dual center is analytically reducible
at every $E\in\Sigma_{v,\alpha}^{+}\setminus\mathcal Z$,
where $\mathcal Z\subset\Sigma_{v,\alpha}^{+}$ is a Borel set of
Hausdorff dimension zero.
Then, for Lebesgue almost every $\theta\in\T$,
$H_{v,\alpha,\theta}$ exhibits Anderson localization
on $\Sigma_{v,\alpha}^{+}$.
\end{theorem}

This criterion suggests an approach to nonperturbative localization
via higher-dimensional almost reducibility.
By quantitative global theory \cite{GJYZ,GJ}, the dual
center is subcritical: for every $E\in\Sigma_{v,\alpha}^{+}$,
\[
 L_j\bigl(\alpha,M_E(\cdot+\ii\varepsilon)\bigr)=0,
 \qquad
 1\leq j\leq 2\kappa(E),\quad
 |\varepsilon|<\frac{L(E)}{2\pi}.
\]
The higher-dimensional almost reducibility conjecture \cite{WZ}
would imply $(\alpha, M_E)$ is almost reducible: 
\begin{equation}\label{eq:ae-center-normal-form}
 Z_E(x+\alpha)^{-1}M_E(x)Z_E(x)
 =A_E+F_E(x),
\end{equation}
where $A_E\in\mathrm{GL}(m,\C)$ is independent of $x$ and depends analytically on $E$.
Let $\lambda_1(E),\ldots,\lambda_m(E)$ denote its eigenvalues,
counted with algebraic multiplicity, and set
\[
 g(E,t)
 =\prod_{i\neq j}
 \bigl(\lambda_i(E)-\ee^{2\pi\ii t}\lambda_j(E)\bigr).
\]
The nondegeneracy condition of Wang, Xu, You and Zhou
\cite[Definition~1.1]{WXYZ} requires that, for some
$r\in\N$ and $c>0$,
\begin{equation}\label{eq:ae-center-nondegeneracy}
 \inf_{E\in I,\ t\in\T}
 \max_{0\leq\ell\leq r}
 \bigl|\partial_E^\ell g(E,t)\bigr|
 \geq c
\end{equation}
on the energy interval $I$ under consideration.
This condition concerns the relative motion of the eigenvalues.
The individual eigenphases may vary monotonically with energy while
their differences remain constant.
This obstruction is absent for a single pair of conjugate
eigenvalues with a nonconstant eigenphase.
For $\alpha\in\mathrm{DC}_1$, if \eqref{eq:ae-center-nondegeneracy} holds
and $F_E(x)$ is sufficiently small in the analytic norm in $(E,x)$,
\cite[Theorem~1.3]{WXYZ} gives analytic reducibility
outside a set of energies of Hausdorff dimension zero.
A countable cover by such intervals would then yield
nonperturbative Anderson localization by
Theorem~\ref{thm:ae-localization}.

The difficulty is thus to pass from almost reducibility at each energy
 to reducibility for almost every energy.
This is closely related to an open problem of Fayad and Krikorian
\cite[Question~32]{FayadKrikorianICM}.
For quasiperiodic Schr\"odinger operators on a strip, one may ask
whether the associated symplectic cocycle is analytically reducible
for Lebesgue almost every energy with vanishing largest Lyapunov
exponent.\footnote{Q.~Zhou thanks R.~Krikorian and B.~Fayad for
illuminating discussions on this question.}
For progress on almost reducibility, see Avila, Krikorian and Pan
\cite{AKP}.

During the final revision of this paper, Cao, Shi and Zhang
\cite{CSZNonperturbative} and Ge and Jitomirskaya
\cite{GJNonperturbative} independently announced proofs of
nonperturbative Anderson localization for analytic one-frequency
Schr\"odinger operators with Diophantine frequencies in the entire
positive Lyapunov exponent regime.
See also the discussion in the AI statement.

\endgroup

\subsection{Ideas of the proof} 
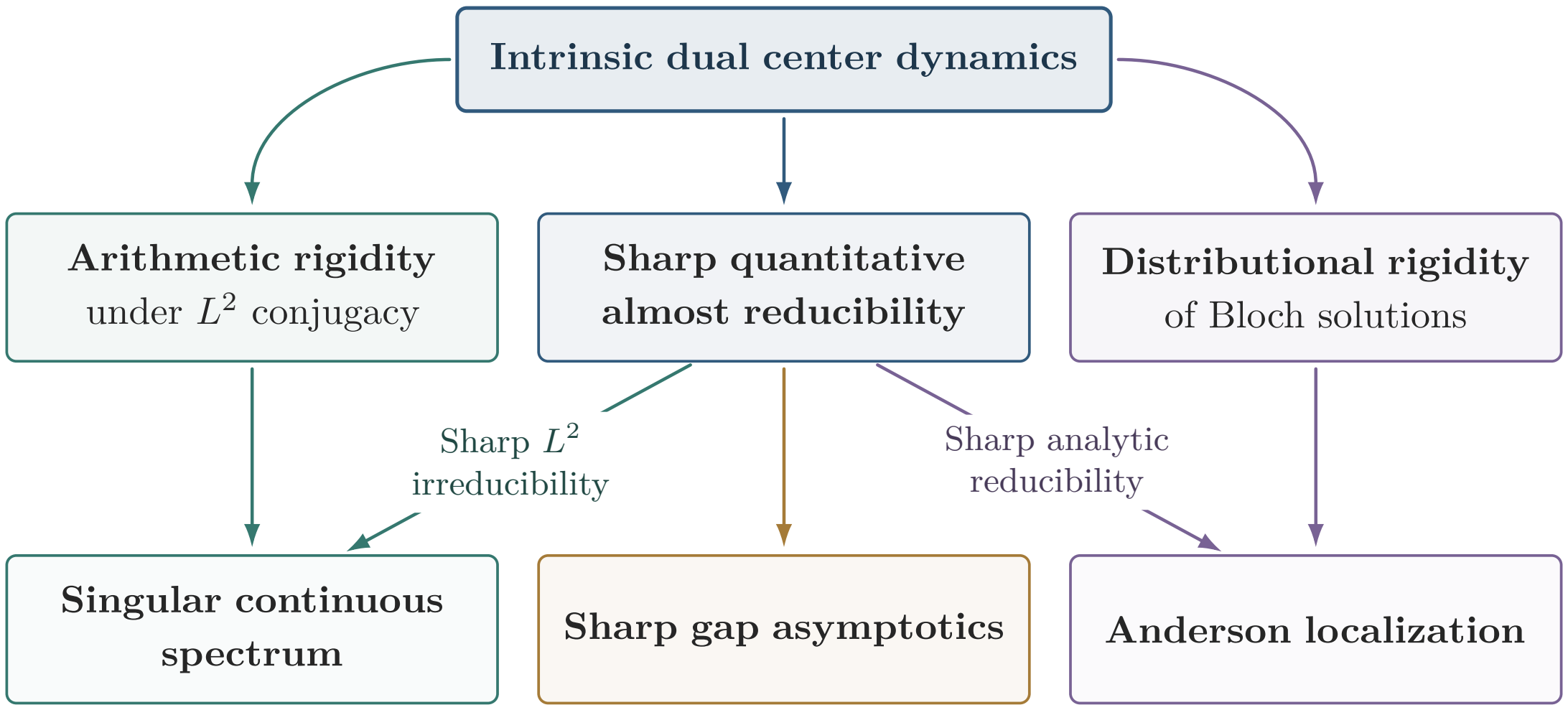
\begin{figure}[htbp]
\centering
\begingroup

\definecolor{dynblue}{HTML}{315A7D}
\definecolor{arithgreen}{HTML}{35786F}
\definecolor{regpurple}{HTML}{786294}
\definecolor{gapgold}{HTML}{A57B38}

\begin{adjustbox}{max width=\linewidth}
\begin{tikzpicture}[
  font=\fontsize{10}{12}\selectfont,
  box/.style={
    rectangle,
    rounded corners=2.5pt,
    draw,
    line width=.7pt,
    align=center,
    text width=4.1cm,
    minimum height=1.36cm,
    inner xsep=6pt,
    inner ysep=7pt,
    outer sep=0pt,
    text=black!85
  },
  arrow/.style={
    -{Latex[length=2.2mm,width=1.5mm]},
    line width=.85pt,
    line cap=round,
    shorten <=2pt,
    shorten >=2pt
  },
  annotation/.style={
    font=\fontsize{9}{11}\selectfont,
    align=center,
    fill=white,
    inner xsep=5pt,
    inner ysep=3pt,
    rounded corners=2pt
  }
]

\node[
  box,
  draw=dynblue,
  fill=dynblue!11,
  text=dynblue!60!black,
  line width=.95pt,
  text width=5.6cm,
  minimum height=.95cm
] (center) at (0,0)
  {\textbf{Intrinsic dual center dynamics}};

\node[
  box,
  draw=arithgreen,
  fill=arithgreen!6
] (arithmetic) at (-4.9,-2.1)
  {\textbf{Arithmetic rigidity}\\[2pt]
   under $L^2$ conjugacy};

\node[
  box,
  draw=dynblue,
  fill=dynblue!7
] (qar) at (0,-2.1)
  {\textbf{Sharp quantitative}\\[2pt]
   \textbf{almost reducibility}};

\node[
  box,
  draw=regpurple,
  fill=regpurple!6
] (distributional) at (4.9,-2.1)
  {\textbf{Distributional rigidity}\\[2pt]
   of Bloch solutions};

\node[
  box,
  draw=arithgreen,
  fill=arithgreen!3
] (sc) at (-4.9,-5.25)
  {\textbf{Singular continuous}\\[2pt]
   \textbf{spectrum}};

\node[
  box,
  draw=gapgold,
  fill=gapgold!6
] (gaps) at (0,-5.25)
  {\textbf{Sharp gap asymptotics}};

\node[
  box,
  draw=regpurple,
  fill=regpurple!3
] (al) at (4.9,-5.25)
  {\textbf{Anderson localization}};

\draw[arrow,draw=arithgreen]
  (center.west)
  to[out=180,in=90]
  (arithmetic.north);

\draw[arrow,draw=dynblue]
  (center.south) -- (qar.north);

\draw[arrow,draw=regpurple]
  (center.east)
  to[out=0,in=90]
  (distributional.north);

\draw[arrow,draw=arithgreen]
  (arithmetic.south) -- (sc.north);

\draw[arrow,draw=gapgold]
  (qar.south) -- (gaps.north);

\draw[arrow,draw=regpurple]
  (distributional.south) -- (al.north);

\draw[arrow,draw=arithgreen]
  ([xshift=-8mm]qar.south)
  --
  node[
    annotation,
    pos=.52,
    text=arithgreen!60!black
  ] {Sharp $L^2$\\irreducibility}
  ([xshift=8mm]sc.north);

\draw[arrow,draw=regpurple]
  ([xshift=8mm]qar.south)
  --
  node[
    annotation,
    pos=.52,
    text=regpurple!60!black
  ] {Sharp analytic\\reducibility}
  ([xshift=-8mm]al.north);

\end{tikzpicture}
\end{adjustbox}

\endgroup
\caption{The center dynamics.}
\label{fig:rigidity-framework}
\end{figure}

Figure~\ref{fig:rigidity-framework} summarizes the argument.
Both rigidity results concern the intrinsic dual center.
Sharp quantitative almost reducibility connects these results to
the spectral conclusions and gives the gap asymptotics.

\subsubsection*{Sharp quantitative reducibility and sharp quantitative version of Aubry duality.}
For the subcritical almost Mathieu cocycle, the arithmetic
threshold for reducibility is determined by $-\ln|\lambda|$
\cite{GYZ}. Theorem~\ref{thm:sharp-reducibility} gives the
corresponding dichotomy for the intrinsic Type~I center, with
$L(E)$ in place of $-\ln|\lambda|$. Writing
$\rho_E=\rho(\alpha,\widehat C_E)$, we have
\[
\begin{aligned}
\delta(\alpha,\rho_E)<L(E)
&\quad\Longrightarrow\quad
C^\omega\text{-reducibility},\\
\delta(\alpha,\rho_E)>L(E)
&\quad\Longrightarrow\quad
L^2\text{-irreducibility}.
\end{aligned}
\]
The first assertion follows from the sharp reducibility theorem
of \cite{GYZ} and the subcritical radius identified in \cite{GJ}.
It remains to prove the second assertion for a general
Type~I center. Sharp analytic irreducibility is known for the
almost Mathieu cocycle
\cite{JLPhase,GYZ}; our conclusion concerns general Type~I
centers and excludes even square-integrable conjugacies.
The main new estimate is a sharp lower bound on the resonant
upper-triangular coefficient. This follows from a sharp quantitative
version of Aubry duality.

For the almost Mathieu operator, Puig's duality argument
\cite{PuigCantor} excludes reducibility to $\pm I_2$.
Avila, You and Zhou \cite{AYZDry} developed quantitative
Aubry duality and showed that the dual cocycle cannot be
conjugated too close to the identity with a controlled
conjugacy.
Ge, You and Zhou \cite{GYZ} obtained sharp exponential
lower bounds on the resonant terms, matching the upper
bounds from almost reducibility. For Type~I operators, the all-frequency
argument of \cite{GJYRobust} shows that the Schr\"odinger cocycle
is not analytically conjugate to a rotation-valued cocycle
with zero mean angle. Li, Xu and Zhou
\cite{LXZ} obtained a quantitative obstruction
to scalar center dynamics, uniform in the degree of finite-range
approximations. In Appendix~\ref{app:sharp-duality} we obtain the sharp exponent
$L(E)$, uniformly in the degree of the truncation.
We can thus pass to the infinite-range dual.
At sufficiently resonant scales, the resulting lower
bound matches the upper bound from structured almost reducibility.
Together with the determinant growth estimates of \cite{LYZExact},
this gives $L^2$ irreducibility.

The Ten Martini theorem for Type~I operators \cite{GJYRobust}
establishes Cantor spectrum. Opening of the labelled gaps in the
supercritical and subcritical regimes was proved in \cite{LXZ} and
\cite{LiSubcriticalDry,GeSubcriticalDry}, respectively. For gaps accumulating at a supercritical
Type~I energy $E$, Theorem~\ref{thm:gap-decay} gives the exact
exponential decay rate $L(E)$.
By sharp Aubry duality, we get a lower bound for the parabolic
coefficients with the same exponential rate as the upper bound.
The gap lengths are then estimated in terms of these coefficients
as in \cite{LXZ}. This extends the almost Mathieu gap asymptotics
of \cite{GYZ} to general analytic potentials under a local Type~I
hypothesis. The rate now depends on the energy.

\subsubsection*{Arithmetic rigidity and exclusion of eigenvalues}
At a fixed Diophantine frequency, Theorem~\ref{thm:phase-drift}
gives, to our knowledge, the first sharp phase-arithmetic criterion
for singular continuous spectrum in the supercritical Type~I
regime without reflection symmetry. In the palindromic arguments of
\cite{JitomirskayaSimon,JLPhase,LiuDoubledGordon}, evenness is used
to turn phase resonances into approximate reflections of the sampled
potential.

Here we use the phase resonance on the dual side.
For $E\in\mathcal S_\theta$, an eigenfunction would give an
$L^2$ conjugacy of the dual center to a constant rotation.
By Theorem~\ref{thm:main}, the rotation number of the center
would then have the same resonance exponent as $\theta-\sigma_E$.
The sharp $L^2$ irreducibility of the dual center
(Theorem~\ref{thm:sharp-reducibility}) then excludes eigenvalues.

To prove Theorem~\ref{thm:main}, we use almost localization
to construct analytic approximate conjugacies and show that
their degrees are eventually constant when $\beta(\alpha)=0$.

\subsubsection*{Distributional rigidity and localization}
One approach to Anderson localization is to use Green's function
estimates to control resonances at different scales.
This gives exponential decay of generalized eigenfunctions
\cite{HanSchlag,J99,BourgainGoldstein}.
Another approach is via reducibility and Aubry duality
\cite{AYZTransition}. Analytic Bloch waves of the dual system give
exponentially decaying eigenfunctions. The main difficulty is to
prove the completeness \cite{YouZhouEmbedding}: the corresponding
eigenvalues must carry the full spectral measure.

Avila, You and Zhou \cite{AYZTransition} prove completeness
by combining quantitative reducibility with estimates on these
eigenfunctions. See also Jitomirskaya and Kachkovskiy \cite{JK}
for an abstract duality criterion based on $L^2$ reducibility.
The arithmetic Aubry duality of Ge and You \cite{GYArithmetic}
allows one to use the arithmetic properties of the phase in
the proof of completeness.

For general Type~I potentials, Ge and Jitomirskaya \cite{GJ}
introduced the intrinsic center and the rotation pair.
These allow one to use duality without assuming evenness.
They use the absolute continuity of the IDS to deduce localization
for almost every phase from reducibility of the center.

On the other hand, Li, Wang, You and Zhou \cite{LWYZCenter}
showed that if the center is analytically reducible, then any
$\ell^1$ eigenfunction decays exponentially.
Their localization proof starts from Eliasson's complete
family of $\ell^1$ eigenfunctions
\cite{EliassonLocalization}. They then use the absolute continuity of the IDS to remove
the exceptional energies at which reducibility of the center
is not known.

Notice that the $\ell^1$ assumption ensures continuity of the
Fourier transform, allowing one to write the dual equation in
the center.
We do not need to establish pure point spectrum first.
We start instead from an arbitrary polynomially bounded generalized
eigenfunction. Its Fourier transform may only be a distribution.
We extend the center representation to this class and obtain
a nonzero distributional Bloch solution with multiplier
$\ee^{2\pi\ii(\theta-\sigma_E)}$.

Since our arithmetic condition is on this multiplier, we cannot
apply the sharp reducibility theorem of \cite{GYZ} directly.
In the proof of Theorem~\ref{thm:distributional-rigidity},
we combine Proposition~\ref{prop:distributional-quantization}(2)
with quantitative almost reducibility. If the center is not
analytically reducible, then $\delta(\alpha,\theta-\sigma_E)\geq L(E)$.
Thus for $E\in\mathcal A_\theta$ we get analytic reducibility.

In the reduced coordinates, the distributional solution has only
finitely many nonzero Fourier coefficients and hence is analytic.
Sharp reducibility estimates give exponential decay of the original
generalized eigenfunction.
Every polynomially bounded generalized eigenfunction therefore
decays exponentially. By Schnol's theorem we get Anderson localization,
without a separate completeness argument.

\section{Preliminaries}
\label{sec:common}

\subsection{Conventions}
Let $ \T=\R/\Z $ and $ 2\T=\R/2\Z $. On $ \T $ and $ 2\T $ we use  Lebesgue measure. 
We denote the set of Diophantine frequencies by
\[
 \mathrm{DC}_1
 :=\bigcup_{\kappa>0,\,\tau>1}
 \left\{\alpha\in\R\setminus\Q:
 \|k\alpha\|_\T\geq\kappa|k|^{-\tau}
 \text{ for every }k\in\Z\setminus\{0\}\right\}.
\]
In particular, $ \alpha\in\mathrm{DC}_1 $ implies $ \beta(\alpha)=0 $. In our main results we assume $ \beta(\alpha)=0 $. For the phase transition in Theorem~\ref{thm:phase-drift} we further assume $ \alpha\in\mathrm{DC}_1 $.
For $ h>0 $, set
\(
\T_h:=\{\theta\in\C/\Z:|\Im\theta|<h\}.
\) 
For a finite-dimensional normed space $X$, let $ C_h^\omega(\T,X) $ denote the $X$-valued bounded holomorphic functions  on $ \T_h $, equipped with
\(
\|F\|_h:=\sup_{\theta\in\T_h}\|F(\theta)\|.
\)
For $ h=0 $, this means $ \|F\|_0:=\sup_{\theta\in\T}\|F(\theta)\| $. For a family $ F^E $ continuous in $ E\in\I $, write
\(
\|F\|_{\I,h}:=\sup_{E\in\I}\|F^E\|_h.
\)
For a matrix-valued function $F$ with rows $ F(x,k) $ indexed by $ -d\leq k\leq d-1 $ and $ \eta>0 $, define the weighted analytic norms
\[
 \tnorm{F}_h^\eta
 :=\sum_{k=-d}^{d-1}\ee^{-2\pi\eta|k|}\|F(\cdot,k)\|_h,
 \qquad
 \tnorm{F}_{\I,h}^\eta
 :=\sup_{E\in\I}\tnorm{F^E}_h^\eta.
\]
When $ d'>d $, the norm $ \tnorm{F^d-F^{d'}}_{\I,h}^\eta $ is taken over the common rows $ -d\leq k\leq d-1 $. For $ v(x)=\sum_{k\in\Z}\widehat v_k\ee^{2\pi\ii kx} $, we write
\[
 v_d(x):=\sum_{|k|\leq d}\widehat v_k\ee^{2\pi\ii kx}
\]
for its Fourier truncation. When we use the $2d$-dimensional transfer matrix $ L^{E,d} $, we assume $ \widehat v_d\ne0 $.

For real- or group-valued analytic functions, we impose the range condition only on the real torus and extend the functions holomorphically to $ \T_h $.
For a matrix-valued analytic function $A$, we write $ A(z)^\sharp:=A(\overline z)^* $. We use the Euclidean norm for vectors and the induced operator norm for matrices.
We use the standard symplectic matrix \(\mathcal J_2=\begin{pmatrix}0&-1\\1&0\end{pmatrix}\) and the Cayley element \(\mathcal C=\frac1{\sqrt{2\ii}}
             \begin{pmatrix}1&-\ii\\1&\ii\end{pmatrix}\).
It is easy to see that $ \det\mathcal C=1 $ and $ \mathcal C\SL(2,\R)\mathcal C^{-1}=\mathrm{SU}(1,1) $.
In particular, for $R_\phi=\begin{pmatrix}\cos2\pi \phi&-\sin2\pi \phi\\
\sin2\pi \phi&\cos2\pi \phi\end{pmatrix}$, \(\mathcal C R_\phi\mathcal C^{-1}
 =\begin{pmatrix}\ee^{-2\pi\ii \phi}&0\\
                  0&\ee^{2\pi\ii \phi}\end{pmatrix}\).

\subsection{Distributions}
Let $ \mathcal D'(\T) $ be the space of distributions, the continuous dual of $ C^\infty(\T) $. For $ u\in\mathcal D'(\T) $, write $ \widehat u_k=\langle u,\ee^{-2\pi\ii k\cdot}\rangle $.
These coefficients have at most polynomial growth. Conversely, any sequence $ (\widehat u_k)_{k\in\Z} $ with $ |\widehat u_k|\leq C(1+|k|)^N $ uniquely defines a distribution $u$ by
\[
 \langle u,\varphi\rangle
 :=\sum_{k\in\Z}\widehat u_k\widehat\varphi_{-k},
 \qquad \varphi\in C^\infty(\T).
\]
Here $ \widehat\varphi_k:=\int_\T\varphi(x)\ee^{-2\pi\ii kx}\,\dd x $. Indeed, $u$ can be written as $ u=\sum_{k\in\Z}\widehat u_k\ee^{2\pi\ii kx} $, with convergence in $ \mathcal D'(\T) $: for the partial sums $ S_M(x):=\sum_{|k|\leq M}\widehat u_k\ee^{2\pi\ii kx} $, we have
\[
 \langle S_M,\varphi\rangle
 =\sum_{|k|\leq M}\widehat u_k\widehat\varphi_{-k}
 \longrightarrow\langle u,\varphi\rangle,
 \qquad \varphi\in C^\infty(\T).
\]
Every distribution belongs to $ H^{-s}(\T) $ for some $ s\geq0 $. For any $ \tau\in\R $, translation is defined by
$\langle u(\cdot+\tau),\varphi\rangle
:=\langle u,\varphi(\cdot-\tau)\rangle$. In particular,
\(
 \widehat{u(\cdot+\tau)}_k
 =\langle u,\ee^{-2\pi\ii k(\cdot-\tau)}\rangle
 =\ee^{2\pi\ii k\tau}\widehat u_k.
\)
For $ f\in C^\infty(\T) $, the product $ fu $ is defined by $ \langle fu,\varphi\rangle:=\langle u,f\varphi\rangle $. For $ p>0 $, the same statements hold on $ p\T $ with Fourier indices $ k\in p^{-1}\Z $.
\subsection{Lyapunov exponent and Type I energies}\label{type1}
We denote by $ (\alpha,A) $ the cocycle $ (x,w)\mapsto(x+\alpha,A(x)w) $. For $ n\geq1 $, set
\[
 A_n(x)=A(x+(n-1)\alpha)\cdots A(x),\qquad
 A_0=I,\qquad A_{-n}(x)=A_n(x-n\alpha)^{-1}.
\]
Its Lyapunov exponent is
\[
 L(\alpha,A)=\lim_{n\to\infty}\frac1n
       \int_\T\ln\|A_n(x)\|\dd x.
\]
The transfer matrix of the Schr\"odinger equation is
\begin{equation}\label{eq:schrodinger}
 S_E^v(x)=\begin{pmatrix}E-v(x)&-1\\1&0\end{pmatrix}.
\end{equation}
Write $ L(E)=L(\alpha,S_E^v) $, $ L_\varepsilon(E)=L(\alpha,S_E^v(\cdot+\ii\varepsilon)) $, and $ h(E)=L(E)/(2\pi) $. The complexified Lyapunov exponent is even, convex, and piecewise affine, with slopes in $ 2\pi\Z $ \cite{AvilaGlobal}.
The $T$-acceleration is its right slope, divided by $ 2\pi $, at the first nonnegative turning point, with value zero if no such point exists. An energy is called \emph{Type I} if this $T$-acceleration equals one \cite{GJYPuig,GJ}.
The operator $ H_{v,\alpha,\theta} $ is called \emph{Type I} if every energy $ E\in\Sigma_{v,\alpha} $ is Type I. Denote the Type I spectral energies by $ \Sigma_{v,\alpha}^{1} $ and set
\[
 \Sigma_{v,\alpha}^{1,+}
 =\{E\in\Sigma_{v,\alpha}^{1}:L(E)>0\}.
\]
For a spectral energy with positive Lyapunov exponent, the Type I condition reads
\[
 L_\varepsilon(E)=L(E)+2\pi\varepsilon
 \quad\text{for all sufficiently small }\varepsilon>0.
\]

An analytic cocycle $ (\alpha,A) $ is subcritical if $ L(\alpha,A(\cdot+\ii y))=0 $ for all sufficiently small $ |y| $. A width $ r>0 $ is called a \emph{subcritical radius} if $A$ extends holomorphically to $ \T_r $ and $ L(\alpha,A(\cdot+\ii y))=0 $ for every $ |y|<r $.
The \emph{maximal subcritical radius} is the supremum of all such widths. The width of analytic extension is specified separately.

\begin{lemma}[{\cite{Furman}}]\label{lem:uniform-growth}
    Let $ \alpha\in\R\setminus\Q $ and $ A\in C^0(\T,\SL(2,\R)) $. For every $ \varepsilon>0 $, there exists $ N=N(\alpha,A,\varepsilon)>0 $ such that
\[
 \norm{A_n}_0\leq\ee^{(L(\alpha,A)+\varepsilon)|n|},
 \qquad |n|>N.
\]
\end{lemma}
\begin{remark}\label{rem:uniform-growth}
    A compactness argument shows that $N$ can be chosen uniformly for $A$ in a $ C^0 $-compact family on which the Lyapunov exponent is continuous; see, for instance, \cite[Lemma~3.3]{DLYZStability}.
    This applies to the Fourier truncations $ S_E^{v_d} $ of $ S_E^v $.
\end{remark}
\subsection{Rotation number and conjugacy}
\label{subsec:rotation-number}
Our convention for rotations is $ \rho(\alpha,R_t)=t\pmod\Z $. We call $ (\alpha,A) $ $ C^\omega $-reducible to a constant $ C\in\SL(2,\R) $ if
\[
 B(x+\alpha)^{-1}A(x)B(x)=C
\]
for some $ B\in C^\omega(2\T,\SL(2,\R)) $. It is $ L^2 $-reducible to $C$ if the same identity holds almost everywhere for some $ B\in L^2(2\T,\SL(2,\R)) $.
We specify ``to a rotation'' when $ C=R_\psi $.

Assume $ A\in C^0(\T,\mathrm{SL}(2,\R)) $ is homotopic to the identity. Then there exist continuous functions $ \psi:\T\times\T\to\R $ and $ u:\T\times\T\to\R_+ $ such that
$$
    A(x)\cdot\begin{pmatrix}
        \cos 2\pi y\\\sin 2\pi y
    \end{pmatrix}=u(x,y)\begin{pmatrix}
        \cos 2\pi (y+\psi(x,y))\\\sin 2\pi (y+\psi(x,y))
    \end{pmatrix}.
$$ 
The function $ \psi $ is called a \textit{lift} of $ A $. Let $ \mu $ be any probability measure on $ \T\times\T $ which is invariant under the continuous map $ T:(x,y)\mapsto(x+\alpha,y+\psi(x,y)) $ and whose projection onto the first coordinate is Lebesgue measure.
Then the number
$$
    \rho(\alpha,A)=\int\psi\ \dif\mu \mod \Z
$$ 
does not depend on the choices of $ \psi $ and $ \mu $ and is called the \textit{fibered rotation number} of $ (\alpha,A) $, see \cite{gaplabel}. Given $ \phi\in\T $, it is immediate from the definition that
\begin{equation}\label{eq:rotation-estimate} 
    |\rho(\alpha,A)-\phi|\le \lVert A-R_\phi\rVert_{0},
\end{equation} 
where $ \lVert\cdot\rVert_0 $ denotes the $ C^0 $ norm. Any continuous $ B:2\T\to\mathrm{SL}(2,\R) $ is homotopic to $ x\mapsto R_{\frac{nx}{2}} $ for some $ n\in\Z $. We call $n$ the \textit{degree} of $B$ and write $ \deg B=n $.
We say that two real cocycles $ (\alpha,A) $ and $ (\alpha,A') $ are \textit{conjugate over $\R$} if there exists $ B: 2\T\to\mathrm{SL}(2,\R) $ such that
$$
    B(\theta+\alpha)^{-1}A(\theta)B(\theta)=A'(\theta).
$$ 
The fibered rotation number has the following property:
\begin{theorem}[\cite{krikorian2004}]
    If $ (\alpha,A) $ is conjugate to $ (\alpha, A') $ by $ B\in C^0 (2\mathbb{T},\mathrm{SL}(2, \R)) $ with $ \deg B=n $, then we have
    \begin{equation}\label{eq:covariance-double}
	\rho(\alpha, A)=\rho(\alpha, A')+\frac{n\alpha}{2} \mod \Z.
	\end{equation}
\end{theorem}

\subsection{Aubry duality}
The Aubry dual operator on $ \ell^2(\Z) $ is
\begin{equation}\label{eq:aubry-dual}
 (L_{v,\alpha,x}\widehat u)_n
 =\sum_{k\in\Z}\widehat v_k \widehat u_{n+k}
      +2\cos(2\pi(x+n\alpha))\widehat u_n.
\end{equation}
If $ H_{v,\alpha,\theta}\widehat u=E\widehat u $ with polynomially bounded $ \widehat u $, set $ u(x)=\sum_{n\in\Z}\widehat u_n\ee^{2\pi\ii nx}\in\mathcal D'(\T) $.
Then $ (\ee^{2\pi\ii k\theta}u(x+k\alpha))_{k\in\Z} $ is a distributional Bloch solution for $ L_{v,\alpha,x} $. Similarly, if $ L_{v,\alpha,\theta}\widehat u=E\widehat u $ with polynomially bounded $ \widehat u $, set $ u(x)=\sum_{n\in\Z}\widehat u_n\ee^{-2\pi\ii nx}\in\mathcal D'(\T) $.
Then $ (\ee^{-2\pi\ii k\theta}u(x+k\alpha))_{k\in\Z} $ is a distributional Bloch solution for $ H_{v,\alpha,x} $. In both cases, if $ \widehat u\in\ell^2(\Z) $, then $ u\in L^2(\T) $.

\section{Center projection and Bloch representation}
\label{app:center-cutoff}

In this section we interpret the resolvent identities obtained in \cite{GJ} and further studied in \cite{LXZ,LiSubcriticalDry} in terms of projections. We first extend the finite-range formula in \cite[Proposition~A.1]{LiSubcriticalDry} to the infinite-range case.
When passing to the limit, we take $k$, the index of the component we want to estimate, as center of the window. We then use the convergence of the center frames to represent both $ L^2 $ and distributional Bloch solutions uniquely in the center at Type~I energies.

Let $ \alpha\in\R\setminus\Q $, $ v\in C^\omega_{h_1}(\T,\R) $, and $ E\in\R $. We take $ 0<\varepsilon<h_1 $ in the interior of an affine interval of the complexified Lyapunov exponent such that
\[
 L_\varepsilon(E):=L(\alpha,S_E^v(\cdot+\ii\varepsilon))>0,
 \qquad 0<r<\frac{L_\varepsilon(E)}{2\pi}.
\]
Since the cocycles $ (\alpha,S_E^v(\cdot\pm\ii\varepsilon)) $ are regular and have positive Lyapunov exponent, they are uniformly hyperbolic by \cite[Theorem~6]{AvilaGlobal}.
By complex Johnson's theorem \cite[Theorem~4.4]{GJYZ}, $ H_{v(\cdot\pm\ii\varepsilon),\alpha,\theta}-E $ is invertible for any $ \theta\in\T $. To complexify the dual phase, we now consider
\[
 (H^{\epsilon}_{v(\cdot\pm\ii\varepsilon),\alpha,\theta}u)_n
 =\ee^{-2\pi \epsilon}u_{n+1}+\ee^{2\pi \epsilon}u_{n-1}
   +v(\theta+n\alpha\pm\ii\varepsilon)u_n.
\]
Its transfer cocycle is conjugate to $ \ee^{2\pi \epsilon}S_E^v(\cdot\pm\ii\varepsilon) $ by a constant matrix. By unique ergodicity, the growth rates along the two invariant directions are uniform and are given by $ 2\pi \epsilon-L_\varepsilon(E) $ and $ 2\pi \epsilon+L_\varepsilon(E) $. Since these rates have opposite signs for $ 2\pi|\epsilon|<L_\varepsilon(E) $, the exponential dichotomy
persists and $ H^{\epsilon}_{v(\cdot\pm\ii\varepsilon),\alpha,\theta}-E $ is invertible for every $ \theta\in\T $.

By Aubry duality and the phase independence of the spectra, $ L_{v(\cdot\pm\ii\varepsilon),\alpha,x}-E $ is invertible whenever $ |\Im x|<L_\varepsilon(E)/2\pi $.
Its inverse is holomorphic on this strip, and compactness then gives
\[
 \max_{\pm}\sup_{x\in\overline{\T_r}}
 \bigl\|(L_{v(\cdot\pm\ii\varepsilon),\alpha,x}-E)^{-1}\bigr\|
 \leq C_r.
\]

For the Fourier truncations $ v_d $ with $d$ sufficiently large, the truncated resolvents exist. The resolvent identity therefore gives
\begin{equation}\label{eq:center-resolvent-convergence}
 \begin{aligned}
 \sup_{x\in\overline{\T_r}}
 \bigl\|(L_{v_d(\cdot\pm\ii\varepsilon),\alpha,x}-E)^{-1}
       -(L_{v(\cdot\pm\ii\varepsilon),\alpha,x}-E)^{-1}\bigr\|\leq 2C_r^2\sum_{|j|>d}|\widehat v_j|\ee^{2\pi\varepsilon|j|}
 \leq C_r'\ee^{-2\pi(h_1-\varepsilon)d},
 \end{aligned}
\end{equation}
where $ C_r' $ is independent of $d$. For $ w\in\{v,v_d\} $, write
\[
 g_{w(\cdot\pm\ii\varepsilon)}^\ell(E,x,k)
 =\langle\delta_k,
 (L_{w(\cdot\pm\ii\varepsilon),\alpha,x}-E)^{-1}
 \delta_\ell\rangle
\]
Define $ G(E,x;k,\ell) $ for $ k,\ell\in\Z $ by
\[
 G(E,x;k,\ell)
 =
 \ee^{2\pi\varepsilon(k-\ell)}
 g_{v(\cdot-\ii\varepsilon)}^\ell(E,x,k)
 -
 \ee^{-2\pi\varepsilon(k-\ell)}
 g_{v(\cdot+\ii\varepsilon)}^\ell(E,x,k).
\]
For the truncated potential, let $ G_d(E,x)\in\C^{2d\times2d} $ be the matrix with rows and columns indexed by $ d-1,\ldots,-d $ in this order. We put
\[
 \begin{aligned}
 (G_d)_{k,\ell}(E,x)
 &=\ee^{2\pi\varepsilon(k-\ell)}
 g_{v_d(\cdot-\ii\varepsilon)}^\ell(E,x,k)
 -\ee^{-2\pi\varepsilon(k-\ell)}
 g_{v_d(\cdot+\ii\varepsilon)}^\ell(E,x,k).
 \end{aligned}
\]
Here $ -d\leq k,\ell\leq d-1 $. By translation covariance, we have $ G(E,x+k\alpha;0,j)=G(E,x;k,k+j) $.

Fix $d$. For any $ k\in\Z $, we define the embedding $ \Lambda_k $ of the window centered at $k$ by
\[
 \Lambda_k:\C^{2d}\longrightarrow\ell^2(\Z),\qquad
 \Lambda_ke_{d-j}=\delta_{k+j},\qquad -d\leq j\leq d-1.
\]
Then for any $ u\in\ell^2(\Z) $, we have $ (\Lambda_k^*u)_{d-j}=u_{k+j} $ on this window. Here we omit the dependence of $ \Lambda_k $ on $d$. For $ k\in\Z $, let $ \mathbf1_{\cdot<k} $ denote the diagonal operator on sequences defined by $ (\mathbf1_{\cdot<k}u)_j=\mathbf1_{j<k}u_j $.
The infinite-dimensional symplectic matrix centered at $k$ is $ S^k=[\mathbf1_{\cdot<k},L_{v,\alpha,x}] $, with entries
\[
 (S^k)_{j,\ell}
 =(\mathbf1_{j<k}-\mathbf1_{\ell<k})\widehat v_{\ell-j},
 \qquad S=S^0.
\]
The finite-dimensional symplectic matrix $ S_d $ associated with $ v_d $ has rows and columns ordered as $ d-1,\ldots,-d $ and entries
\[
 (S_d)_{j,\ell}
 =S_{j,\ell}\mathbf1_{|\ell-j|\leq d},
 \qquad -d\leq j,\ell\leq d-1.
\]
Thus $ (S^k)_{j,\ell}=S_{j-k,\ell-k} $ and
$(\Lambda_kS_d\Lambda_k^*)_{j,\ell}
=(S^k)_{j,\ell}\mathbf1_{|\ell-j|\leq d}
\to(S^k)_{j,\ell}$ as $d\to\infty$.

\subsection{Long-range hyperbolic projection formula}

\begin{proposition}\label{prop:center-cutoff}
    Define
\[
 \mathcal K^E(x;k,m)=
 \begin{cases}
 \ee^{-2\pi\varepsilon(k-m)}
 g_{v(\cdot+\ii\varepsilon)}^m(E,x,k),&m<k,\\
 \ee^{2\pi\varepsilon(k-m)}
 g_{v(\cdot-\ii\varepsilon)}^m(E,x,k),&m\geq k.
 \end{cases}
\]
    For $ x\in\T_r $, we have $ G(E,x)(L_{v,\alpha,x}-E)=0 $ and
\begin{equation}\label{eq:center-reproduction-operator}
 \begin{aligned}
 \bigl[I-G(E,x)S^k\bigr]_{k,\ell}
 =\delta_{k\ell}
   -\sum_{j\in\Z}G(E,x;k,j)(S^k)_{j,\ell}=\bigl[\mathcal K^E(x)(L_{v,\alpha,x}-E)\bigr]_{k,\ell}.
 \end{aligned}
\end{equation}
    Moreover, uniformly in $ k,m $,
\[
 \|\mathcal K^E(\cdot;k,m)\|_r
 \leq C_r\ee^{-2\pi\varepsilon|k-m|}.
\]
\end{proposition}

\begin{proof}
    Let $ \mathcal K^{E,d} $ be defined as above with $v$ replaced by $v_d$. By \cite[Proposition~A.1]{LiSubcriticalDry},
\[
 \bigl[I-\Lambda_kG_d(E,x+k\alpha)S_d\Lambda_k^*\bigr]_{k,\ell}
 =\bigl[\mathcal K^{E,d}(x)(L_{v_d,\alpha,x}-E)\bigr]_{k,\ell}.
\]
    By \eqref{eq:center-resolvent-convergence} and the exponential decay of the Fourier coefficients, we have
\begin{equation}\label{eq:center-product-bounds}
 \begin{aligned}
 \bigl\|(G_d)_{0,j}(E,\cdot+k\alpha)
              (S_d)_{j,\ell-k}\bigr\|_r
 &\leq C_r\ee^{-2\pi(h_1-\varepsilon)|j|}
             \ee^{-2\pi h_1|\ell-k|},\\
 \bigl\|\mathcal K^{E,d}(\cdot;k,j)
       (L_{v_d,\alpha,\cdot}-E)_{j,\ell}\bigr\|_r
 &\leq C_r\ee^{-2\pi\varepsilon|k-j|}
             \ee^{-2\pi h_1|j-\ell|},
 \end{aligned}
\end{equation}
    where terms outside the finite window in the first line are zero. For each $ k,\ell $, both majorants are summable in $j$, with bounds independent of $d$. Dominated convergence yields
\[
 \begin{aligned}
 \lim_{d\to\infty}
 \bigl[I-\Lambda_kG_d(E,x+k\alpha)S_d\Lambda_k^*\bigr]_{k,\ell}
 =\bigl[I-G(E,x)S^k\bigr]_{k,\ell}=\bigl[\mathcal K^E(x)(L_{v,\alpha,x}-E)\bigr]_{k,\ell},
 \end{aligned}
\]
    where the first equality uses translation covariance. This proves \eqref{eq:center-reproduction-operator}. Moreover,
\[
 \|\mathcal K^E(\cdot;k,m)\|_r
 =\lim_{d\to\infty}\|\mathcal K^{E,d}(\cdot;k,m)\|_r
 \leq C_r\ee^{-2\pi\varepsilon|k-m|}.
\]
    A direct calculation gives $ G(E,x)(L_{v,\alpha,x}-E)=0 $.
\end{proof}

\begin{corollary}\label{cor:center-reproduction}
    Under the hypotheses of Proposition~\ref{prop:center-cutoff}, let $ s\geq0 $ and $ u\in\ell^\infty(\Z;H^{-s}(\T)) $. If $ (L_{v,\alpha,\cdot}-E)u=0 $, then
\[
 (I-G(E,\cdot)S)u=0.
\]
    Thus $ u\in\Ran(G(E,\cdot)S) $.
\end{corollary}

\begin{proof}
    By the Sobolev multiplier estimate, we have
$\|Af\|_{H^{-s}}\leq C_s\left(\sum_{m\in\mathbb Z}
\langle m\rangle^s e^{-2\pi r|m|}\right)
\|A\|_r\|f\|_{H^{-s}}=C_{s,r}\|A\|_r\|f\|_{H^{-s}}$.
    Let $ M=\sup_\ell\|u_\ell\|_{H^{-s}(\T)}<\infty $. Then for any $k$ we have
\[
 \begin{aligned}
 \sum_{j,\ell\in\Z}
 \bigl\|\mathcal K^E(\cdot;k,j)
 (L_{v,\alpha,\cdot}-E)_{j,\ell}u_\ell\bigr\|_{H^{-s}(\T)}\leq C_{s,r}M\sum_{j,\ell\in\Z}
 \ee^{-2\pi\varepsilon|k-j|}\ee^{-2\pi h_1|j-\ell|}<\infty.
 \end{aligned}
\]
    Thus the series on the right-hand side of \eqref{eq:center-reproduction-operator}, applied to $u$, converges absolutely in $ H^{-s}(\T) $. For the left-hand side we use the first estimate in \eqref{eq:center-product-bounds} and let $d\to\infty$.
    Since $ (L_{v,\alpha,\cdot}-E)u=0 $, we have
\[
 u_k=(G(E,\cdot)S^ku)_k
 \quad\text{in }H^{-s}(\T).
\]
    Since $ \mathbf1_{\cdot<k}-\mathbf1_{\cdot<0} $ has finite support and $ (L_{v,\alpha,x}-E)u=0=G(E,x)(L_{v,\alpha,x}-E) $,
\[
 G(E,x)(S^k-S)u
 =G(E,x)[\mathbf1_{\cdot<k}-\mathbf1_{\cdot<0},L_{v,\alpha,x}-E]u=0.
\]
    Thus $ u_k=(G(E,\cdot)Su)_k $ for every $k$.
\end{proof}

\subsection{Center convergence}

We recall the construction of the intrinsic dual center in \cite{GJ} and the estimates obtained in \cite{LXZ, LiSubcriticalDry}. For projective reality, see \cite[Theorem~4.1, Lemma~12.3]{GJYRobust}.
We state the result in the following general form.
\begin{proposition}
    \label{prop:dual-center}
    Let $ \alpha\in\R\setminus\Q $, $ v\in C^\omega_{h_1}(\T,\R) $, and let $ E\in\R $ be a Type I energy. Take $ 0<\varepsilon<h_1 $ in the first affine interval of $ L_\varepsilon(E) $ with positive slope.
    For every
\[
\frac{L(E)}{2\pi}=h(E)<r<\frac{L_\varepsilon(E)}{2\pi}
\]
    and all sufficiently large $d$, there exist $ B^{E,d}\in C^\omega_r(\T,\mathrm{HSp}(2d,\psi_d,\omega_d)) $ such that
\begin{equation}\label{eq:dual-center-decomposition}
 B^{E,d}(x+\alpha)^{-1}L^{E,d}(x)B^{E,d}(x)
 =\widehat H^{E,d}(x)\diamond
       \ee^{2\pi\ii\rho^{E,d}(x)}\widehat C^{E,d}(x).
\end{equation}
    Here $ \widehat H^{E,d}\in C^\omega_r(\T,\mathrm{HSp}(2d-2)) $, $ \rho^{E,d}\in C^\omega_r(\T,\R) $, and $ \widehat C^{E,d}\in C^\omega_r(\T,\SL(2,\R)) $.
    If $ L(E)>0 $, then for every $ 0<r_0<h(E) $ and all sufficiently large $d$,
\[
 L\bigl(\alpha,\widehat C^{E,d}(\cdot+\ii y)\bigr)
 =L\bigl(\alpha,\widehat C^{E,d}\bigr),\qquad |y|<r_0,
\]
    and this exponent vanishes if $ E\in\Sigma_{v_d,\alpha} $.

    The phases can be chosen compatibly so that
\[
 \|\rho^{E,d}-\rho^E\|_r
 +\|\widehat C^{E,d}-\widehat C_E\|_r\longrightarrow0,
\]
    where $ \rho^E\in C^\omega_r(\T,\R) $ and $ \widehat C_E\in C^\omega_r(\T,\SL(2,\R)) $. If $ E\in\Sigma_{v,\alpha}^{1,+} $, the limiting center cocycle has maximal subcritical radius $ h(E) $. In particular,
\begin{equation}\label{eq:dual-center-subcritical}
 L\bigl(\alpha,\widehat C_E(\cdot+\ii y)\bigr)=0,
 \qquad |y|<h(E).
\end{equation}

    Let $ U^{E,d} $ be the matrix formed by the $d$-th and $ 2d $-th columns of $ B^{E,d} $, written as
\[
 U^{E,d}(x)=
 \begin{pmatrix}
 U^{E,d}(x,d-1)&U^{E,d}(x,d-2)&\cdots&U^{E,d}(x,-d)
 \end{pmatrix}^{\top}.
\]
    These center frames satisfy
\begin{equation}\label{eq:finite-center-identities}
 U^{E,d}(x)^\sharp S_dU^{E,d}(x)=\mathcal J_2,\qquad
 G_d(E,x)=-U^{E,d}(x)\mathcal J_2U^{E,d}(x)^\sharp,
\end{equation}
    for $ x\in\T_r $. For any $ \varepsilon<\eta<h_1 $, the frames above can be chosen with a constant $ K>0 $, independent of $d$, such that the following estimates hold for sufficiently large $d$:
    \begin{enumerate}
        \item[(H1)]
\(
 \tnorm{U^{E,d}}_{r}^\eta\leq K.
\)
        \item[(H2)] For $ d'>d $,
\(
 \tnorm{U^{E,d}-U^{E,d'}}_r^\eta
 \leq K\|v_d-v_{d'}\|_\eta.
\)
        \item[(H3)]
\(
 \|\widehat C^{E,d}-\widehat C_E\|_r
 \leq K\|v_d-v\|_\eta.
\)
\item[(H4)]\(\|\rho^{E,d}\|_r+\|\rho^E\|_r\leq K\).
    \end{enumerate}
    The constants and the lower threshold for $d$ may depend on $ r_0 $, $r$, $ \varepsilon $ and $ \eta $.
\end{proposition}

\begin{remark}\label{rem:center-energy-holomorphy}
    Type I is stable \cite{GJYRobust}. Locally, these data and their limits also admit holomorphic choices in $E$, which can be made global on compact Type I intervals; see \cite{LXZ}.
\end{remark}

\subsection{Representation of Bloch waves in the dual center}
\label{sec:center-representation}

\begin{lemma}\label{lem:center-representation}
    Let $ \alpha\in\R\setminus\Q $, $ v\in C^\omega_{h_1}(\T,\R) $, and let $ E\in\R $ be a Type I energy. Write $ U^E(x,k)=\lim_{d\to\infty}U^{E,d}(x,k) $ for the center frame from Proposition~\ref{prop:dual-center}.
    Let $ s\geq0 $, $ \theta\in\T $, and $ u_0\in H^{-s}(\T) $. Put
\(
 u_k(x)=\ee^{2\pi\ii k\theta}u_0(x+k\alpha)
\)
    for $ k\in\Z $. Then the following are equivalent.
    \begin{enumerate}
        \item $ (L_{v,\alpha,\cdot}u)_k=Eu_k $ in $ H^{-s}(\T) $ for every $ k\in\Z $.
        \item There is a unique $ \mathbf u\in H^{-s}(\T,\C^2) $ such that
\begin{equation}\label{eq:center-representation}
 u_{0}(x)=U^E(x,0)\mathbf u(x)
\end{equation}
        and
\begin{equation}\label{eq:center-bloch-dynamics}
 \ee^{2\pi\ii\rho^E(x)}\widehat C_E(x)\mathbf u(x)
 =\ee^{2\pi\ii\theta}\mathbf u(x+\alpha).
\end{equation}
    \end{enumerate}
    Moreover,
    $ \|\mathbf u\|_{H^{-s}}\leq C_s\|u_0\|_{H^{-s}} $ and $ \mathbf u\ne0 $ if and only if $ u_0\ne0 $. In particular, $ u_0\in L^2(\T) $ gives $ \mathbf u\in L^2(\T,\C^2) $.
\end{lemma}

\begin{proof}
    Fix the shift $ \varepsilon $ as in Proposition~\ref{prop:dual-center}. Then we have
\[
 U^{E,d}(x)^\sharp S_dU^{E,d}(x)=\mathcal J_2,\qquad
 G_d(E,x)=-U^{E,d}(x)\mathcal J_2U^{E,d}(x)^\sharp.
\]
    Since $ \eta<h_1 $, we can pass to the limit by (H1)--(H2), the exponential decay of $S$ and \eqref{eq:center-resolvent-convergence}. Thus we have
\begin{equation}\label{eq:intrinsic-center-kernel}
 U^E(x)^\sharp SU^E(x)=\mathcal J_2,\qquad
 G(E,x)=-U^E(x)\mathcal J_2U^E(x)^\sharp.
\end{equation}
    Assume (1). By Corollary~\ref{cor:center-reproduction}, $ u=GSu $. Set
\(
 \mathbf u:=-\mathcal J_2(U^E)^\sharp Su
\).
    Then \eqref{eq:intrinsic-center-kernel} implies $ u=U^E\mathbf u $, and hence \eqref{eq:center-representation}. If $ \widetilde{\mathbf u} $ also satisfies $ u=U^E\widetilde{\mathbf u} $, \eqref{eq:intrinsic-center-kernel} gives
\(
 \widetilde{\mathbf u}
 =-\mathcal J_2(U^E)^\sharp SU^E\widetilde{\mathbf u}
 =-\mathcal J_2(U^E)^\sharp Su=\mathbf u
\). Thus $ u=U^E\mathbf u $ determines $ \mathbf u $ uniquely. It is nonzero when $u_0\ne0$.
    Taking $ s=0 $ gives the $ L^2 $ assertion. By $ \|u_\ell\|_{H^{-s}}=\|u_0\|_{H^{-s}} $, we have $ \|\mathbf u\|_{H^{-s}}\leq C_{s,r}\|u_0\|_{H^{-s}} $.

    Taking the center columns in \eqref{eq:dual-center-decomposition}, we have
\[
 L^{E,d}(x)U^{E,d}(x)
 =U^{E,d}(x+\alpha)
       \ee^{2\pi\ii\rho^{E,d}(x)}\widehat C^{E,d}(x).
\]
    Consider the shift rows $ -d\leq k\leq d-2 $ in the above equality.
    For any fixed $k$, letting $d\to\infty$ in the corresponding row, we have
\[
 U^E(x,k+1)
 =U^E(x+\alpha,k)
       \ee^{2\pi\ii\rho^E(x)}\widehat C_E(x).
\]
    Since $ u_{k+1}(x)=\ee^{2\pi\ii\theta}u_k(x+\alpha) $, by the uniqueness of the center coordinates we get \eqref{eq:center-bloch-dynamics}.

    Conversely, suppose that $ \mathbf u $ satisfies \eqref{eq:center-representation} and \eqref{eq:center-bloch-dynamics}. By the above identity,
\[
 U^E(x,k+1)\mathbf u(x)=\ee^{2\pi\ii\theta}U^E(x+\alpha,k)\mathbf u(x+\alpha).
\]
    By \eqref{eq:center-representation} and induction in both directions, we get $ u_k(x)=U^E(x,k)\mathbf u(x) $ for all $ k\in\Z $. This also proves the uniqueness in (2).
    For real $x$, by \eqref{eq:intrinsic-center-kernel} we have $ G(E,x)^*=-G(E,x) $. Taking adjoints entrywise in the first identity of Proposition~\ref{prop:center-cutoff}, we get $ (L_{v,\alpha,x}-E)G(E,x)=0 $. Thus by \eqref{eq:intrinsic-center-kernel},
\[
 (L_{v,\alpha,x}-E)U^E(x)=(L_{v,\alpha,x}-E)G(E,x)SU^E(x)=0.
\]
    All sums converge absolutely in each row since $ \|U^E(\cdot,k)\|_r\leq K\ee^{2\pi\eta|k|} $ by (H1), $ |S_{j,\ell}|\leq\|v\|_{h_1}\ee^{-2\pi h_1(|j|+|\ell|)} $ and $ \eta<h_1 $. Multiplying by $ \mathbf u $ gives the dual equation in $ H^{-s}(\T) $. If $u_0=0$, then all $u_k$ vanish and \eqref{eq:intrinsic-center-kernel} gives $ \mathbf u=0 $.
\end{proof}

\section{Sharp $ C^\omega $ reducibility and \texorpdfstring{$ L^2 $}{L2} irreducibility}
\label{sec:sharp-reducibility}

\begin{theorem}\label{thm:sharp-reducibility}
    \label{thm:dual-center-irreducibility}
    Let $ \alpha\in\mathrm{DC}_1 $ and $ E\in\Sigma_{v,\alpha}^{1,+} $.
    \begin{enumerate}
        \item If $ \delta\bigl(\alpha,\rho(\alpha,\widehat C_E)\bigr)<L(E) $, then $ (\alpha,\widehat C_E) $ is $ C^\omega $-reducible. Moreover, the conjugacy can be chosen analytic on a strip of width
 \((L(E)-\delta\bigl(\alpha,\rho(\alpha,\widehat C_E)\bigr)-\varepsilon)/(2\pi)\)
        for any sufficiently small $ \varepsilon>0 $.
        \item If $ L(E)<\delta\bigl(\alpha,\rho(\alpha,\widehat C_E)\bigr) $, then $ (\alpha,\widehat C_E) $ is not $ L^2 $-reducible to any constant.
    \end{enumerate}
\end{theorem}

Let us first recall the following definition from \cite{LYZExact}.
\begin{definition}[Good almost reducibility]\label{def:goodness}
    Let $ (n_s)_{s\geq 1}\subset \Z $ be a finite or infinite sequence of resonances, ordered so that $ 0<|n_1|< |n_2|<\cdots $. If the sequence is finite, denote its last term by $ n_m $ and formally set $ |n_{m+1}|=\infty $. If the sequence is infinite, we assume that
\begin{equation} \label{cond-repulsion}
    \lim\limits_{s\to \infty}\frac{|n_s|}{|n_{s+1}|}=0.
\end{equation}  
    We say that $ (\alpha,A) $ is $ (C_0',C_0, \gamma_0, (n_s)_{s\geq s_0}) $-good if for each $ s\geq s_0 $, writing $ n=|n_s| $ and $ N=|n_{s+1}| $, there exists $ B_n\in C^\omega(\T,\mathrm{PSL}(2,\R)) $ with $ \deg B_n=n_s $, $ \|B_n\|_0\leq C'_0n^{C_0} $ such that
    \begin{equation}\label{alre}
        \begin{aligned}
            B_n^{-1}(\theta+\alpha)A(\theta)B_n(\theta)&=\mathcal C^{-1} \exp 2\pi  \begin{pmatrix}
                \ii t_n &z_n \\ \overline{z_n}&-\ii t_n
            \end{pmatrix}\mathcal C+F_n(\theta),
        \end{aligned}
    \end{equation}
    with
    $
    0\leq \sqrt{t_n^2-|z_n|^2},\, |z_n|\leq \frac{1}{4} ,
    $ 
    and
    $ 
    \|F_n\|_0\leq e^{-\gamma_0 N} .
    $
\end{definition}

Consequently, by \cite[Lemma~2.2]{LYZExact}, for any $ s\geq s_0 $, there exists $ \Phi_n\in C^\omega(\T,\mathrm{PSL}(2,\C)) $ with $ \|\Phi_n\|_0\leq C'_0n^{C_0} $ such that
    \[
        \begin{aligned}
           \Phi_n^{-1}(\theta+\alpha)A(\theta)\Phi_n(\theta)&=\begin{pmatrix}
            e^{2\pi \ii\rho_n}&\nu_n\\
            0&e^{-2\pi \ii\rho_n}
        \end{pmatrix}+H_n(\theta),
        \end{aligned}
    \]
where $ \rho_n=\sqrt{t_n^2-|z_n|^2} $ and $ \|H_n\|_0\leq e^{-\gamma_0N} $. We denote
    \[
        -\frac{\ln \|2\rho_n\|_\T}{n}=\widehat{\eta}_n \in (0,\infty], \qquad
            -\frac{\ln |\nu_n|}{n}= \zeta_n\in (0,\infty].
    \]

By Proposition~\ref{prop:dual-center}, $ (\alpha,\widehat C_E) $ has maximal subcritical radius $ h(E)=L(E)/(2\pi) $. We then have the following corollary.

\begin{corollary}\label{cor:dual-center-good}
    Let $ \alpha\in\mathrm{DC}_1 $, $ E\in \Sigma_{v,\alpha}^{1,+} $. Then for any $ \varepsilon>0 $, there exists $ (n_s)_{s\geq 1}\subset \Z $ and  $ s_0>0 $ such that
    
    \begin{enumerate}
        \item  $ (\alpha,\widehat C_E) $ is $ (C_0'(\widehat C_E,\alpha,\varepsilon),C_0(\alpha),c_0\varepsilon,(n_s)_{s\geq s_0}) $-good.
        \item If $ (n_s)_{s\geq 1} $ is infinite, then for $ s\geq s_0 $,
             $$ -\dfrac{\ln |\nu_{n}|}{n}=\zeta_{n}\in[(1-\varepsilon)2\pi h(E),\infty],$$
        \item  $$
            \zeta_{n}\leq (1+\varepsilon)2\pi h(E), \text{\qquad if\quad}\widehat{\eta}_{n} \geq (1+\varepsilon)2\pi h(E). $$
    \end{enumerate}
    If $ \delta(\alpha,\rho(\alpha,\widehat C_E))\geq L(E) $, the sequence is infinite and
\(\limsup_{s\to\infty}\widehat\eta_{|n_s|}
 =\delta(\alpha,\rho(\alpha,\widehat C_E))\).
\end{corollary}

\begin{proof}
    (1), (2) and the final assertion follow from the Almost Reducibility Theorem \cite{AvilaKAM} and \cite[Proposition~6.2, Lemma~A.1]{LYZExact}, applied on a strip sufficiently close to $ h(E) $, with the width loss absorbed into $ \varepsilon $.
    For (3), fix $ 0<r<r'<h(E) $ independently of $n$ and $d$. The analytic KAM estimates of \cite[Proposition~A.1]{LYZExact} give $ \|B_n\|_0\leq\ee^{o(n)} $, $ \|B_n\|_r\leq\ee^{\pi rn+o(n)} $ and $ \|F_n\|_r\leq\ee^{-cN} $.
    If (3) fails for infinitely many indices $s$, with $ n=|n_s| $ and $ N=|n_{s+1}| $, then (H3) of Proposition~\ref{prop:dual-center} and $ n=o(N) $ allow us to choose $d$ sufficiently large, depending on $n$, so that
\[
 \begin{aligned}
 \|B_n(\cdot+\alpha)^{-1}\widehat C^{E,d}B_n\mp I_2\|_r\leq C\bigl(|\nu_n|+\|2\rho_n\|_\T+\ee^{-cN}\bigr)
       +\|B_n\|_r^2\|\widehat C^{E,d}-\widehat C_E\|_r\leq\ee^{-(1+\frac{\varepsilon}{2})L(E)n},
 \end{aligned}
\]
    Set $ U_d=U^{E,d}B_n $ and $ \rho=\rho^{E,d} $ or $\rho^{E,d}+1/2 $. If $ \deg B_n $ is odd, multiply $ U_d $ by $ \ee^{\pi\ii x} $ and replace $ \rho $ by $ \rho-\alpha/2 $.
    Then $ U_d $ is a periodic normalized frame and $ \|\rho\|_{r'}\leq K $ uniformly in $d$, by Proposition~\ref{prop:dual-center} on the strip of width $ r' $.
    The identity \eqref{eq:dual-center-decomposition} and (H1) give
\[
 \begin{aligned}
 \tnorm{U_d}_{0}^\eta&\leq\ee^{o(n)},\qquad
 \tnorm{U_d}_{r}^\eta\leq\ee^{\pi rn+o(n)},\\
 \tnorm{L^{E,d}U_d
       -\ee^{2\pi\ii\rho(\cdot)}U_d(\cdot+\alpha)}_{r}^\eta
 &\leq\ee^{\pi rn+o(n)}\ee^{-(1+\varepsilon/2)L(E)n}.
 \end{aligned}
\]
    For sufficiently small $ \delta_*>0 $ and large $n$, $ U_d $ and $ \rho $ satisfy \eqref{eq:beta-zero-norm}--\eqref{eq:beta-zero-defect}, contradicting Proposition~\ref{prop:beta-zero}.
\end{proof}

\subsection*{Proof of Theorem~\ref{thm:sharp-reducibility}}

(1) Fix any $ \varepsilon>0 $ such that
\(\delta\bigl(\alpha,\rho(\alpha,\widehat C_E)\bigr)
 <L(E)-\varepsilon<2\pi r<2\pi\tilde r<L(E)
\).
By \cite[Theorem~8]{AvilaKAM} and compactness of $ \mathrm{SO}(2,\R) $, analytic conjugates of $ \widehat C_E $ converge to a fixed rotation on the strip of width $ \tilde r $. Since degree shifts preserve $ \delta $, \cite[Theorem~1.4]{GYZ} implies that $ (\alpha,\widehat C_E) $ is analytically reducible on a strip of width
\((L(E)-\delta\bigl(\alpha,\rho(\alpha,\widehat C_E)\bigr)-\varepsilon)/(2\pi)\),
proving (1).

(2) Set $ A=\widehat C_E $, $ \delta=\delta(\alpha,\rho(\alpha,A))>L(E) $ and
\(
 P_k(x)=\sum_{j=1}^k A_{2j-1}(x)^*A_{2j-1}(x).
\)
Suppose $ B(\cdot+\alpha)^{-1}AB=D $ with $ B\in L^2(2\T,\SL(2,\R)) $ and $ D\in\SL(2,\R) $ constant. Since $ \ln^+\|B^{\pm1}\|\in L^1(2\T) $, $ L(\alpha,D)=L(\alpha,A)=0 $.
We first show that for almost every $x$ and all sufficiently large $k$,
\begin{equation}\label{eq:constant-reduction-growth}
 \begin{cases}
  \det P_k(x)\leq C_xk^2,&D\text{ is elliptic or }\pm I_2,\\
  \det P_k(x)\geq c_xk^3,&D\text{ is nontrivial parabolic},
 \end{cases}
\end{equation}
where $ c_x,C_x>0 $. Indeed, since $ \|B^{-1}\|=\|B\| $, by Birkhoff's ergodic theorem for the rotation $ x\mapsto x+2\alpha $ on $ 2\T $ we have
\[
 \frac{1}{k}\sum_{j=1}^k\|B(x+(2j-1)\alpha)^{\pm1}\|^2\leq C
\]
for almost every $x$ and all sufficiently large $k$. If $D$ is elliptic or $ \pm I_2 $, its powers are bounded, so $ A_m(x)=B(x+m\alpha)D^mB(x)^{-1} $ gives $ \tr P_k(x)\leq C_xk $ and hence $ \det P_k(x)\leq(\tr P_k(x))^2/4\leq C_xk^2 $.
If $D$ is nontrivial parabolic, then $ \|D^m\|\geq c_Dm $ for $ m\geq1 $. By $ D^m=B(x+m\alpha)^{-1}A_m(x)B(x) $ and the Cauchy--Schwarz inequality, we have
\[
 \begin{aligned}
 c_Dk^2
 &\leq\sum_{j=1}^k\|D^{2j-1}\|\leq\|B(x)\|
   \left(\sum_{j=1}^k\|B(x+(2j-1)\alpha)^{-1}\|^2\right)^{1/2}
   (\tr P_k(x))^{1/2}\\
 &\leq C_xk^{1/2}(\tr P_k(x))^{1/2}.
 \end{aligned}
\]
Thus $ \tr P_k(x)\geq c_xk^3 $. Since $ P_k(x)\geq A_1(x)^*A_1(x)>0 $,
\[
 \det P_k(x)\geq
 \frac{\lambda_{\min}(A_1(x)^*A_1(x))}{2}\tr P_k(x)
 \geq c_xk^3,
\]
proving \eqref{eq:constant-reduction-growth}.

On the other hand, by Corollary~\ref{cor:dual-center-good}, there are infinitely many resonant scales. Arguing as in \cite[Section~7.2]{LYZExact}, for any $x$, we have
\begin{equation}\label{eq:center-growth-oscillation}
 \liminf_{k\to\infty}\frac{\ln\det P_k(x)}{\ln k}=2,\qquad
 \limsup_{k\to\infty}\frac{\ln\det P_k(x)}{\ln k}
 \geq4-\frac{2L(E)}{\delta}>2.
\end{equation}
Here $ L(E)/\infty=0 $. The upper limit contradicts the first estimate in \eqref{eq:constant-reduction-growth}, and the lower limit contradicts the second one.
\qed

\begin{remark}\label{rem:measurable-irreducibility}
Suggested by Astra~6.2, the $L^2$-irreducibility in Theorem~\ref{thm:sharp-reducibility}(2) can be improved to measurable irreducibility.
The proof is essentially the same. The only difference is that if $ B $ is only measurable, we have no a priori control on
$ \frac1k\sum_{j=1}^k\|B(x+(2j-1)\alpha)\|^2 $ for a.e. $ x $.
However, note that by good almost reducibility, $ \|A_m(x)\| $ is independent of $ x $ up to a factor $ m^{o(1)} $.
This is enough since we only need to estimate $ \det P_k(x) $ up to a factor $ k^{o(1)} $.

Indeed, suppose that $ B(\cdot+\alpha)^{-1}AB=D $ a.e. with $ B:2\T\to\SL(2,\R) $ measurable.
Put $ X=\{x:\|B(x)\|\leq K\} $ and take $ K $ sufficiently large so that $ |X|>1/2 $.
Since $ |X\cap(X-m\alpha)|>0 $ for any $ m\geq1 $, we can take $ x_m\in X\cap(X-m\alpha) $ such that
\(
 K^{-2}\|D^m\|\leq\|A_m(x_m)\|\leq K^2\|D^m\|.
\)

Fix $ 0<\varepsilon<1 $ in Corollary~\ref{cor:dual-center-good} and put $ \gamma_0=c_0\varepsilon $.
For any sufficiently large $ m $, take $ n=|n_s| $ and $ N=|n_{s+1}| $ such that
$ \ee^{\gamma_0 n/5}\leq m<\ee^{\gamma_0 N/5} $.
Let $ T_n $ be the upper triangular constant above. By Corollary~\ref{cor:dual-center-good}(2),
$ |\nu_n|\leq1 $ and hence $ \|T_n^j\|\leq 1+j $.
By \cite[(4.25)]{AJHolder}, we have
\[
 \|(T_n+H_n)_m-T_n^m\|_0
 \leq Cm^3\ee^{-\gamma_0N}=o(1).
\]
Note that $ \|T_n^m\|\geq1 $ and $ \|\Phi_n^{\pm1}\|_0\leq C_0'n^{C_0}=m^{o(1)} $.
Comparing $ A_m(x) $ with $ A_m(x_m) $, we get
\[
 m^{-o(1)}\|D^m\|\leq\|A_m(x)\|\leq m^{o(1)}\|D^m\|
\]
uniformly in $ x $. If the powers of $ D $ are bounded, we get $ \det P_k(x)\leq k^{2+o(1)} $.
Otherwise $ \|D^m\|\geq c_Dm $ and, as above, $ \det P_k(x)\geq c_x\tr P_k(x)\geq k^{3-o(1)} $.
In both cases we get a contradiction to \eqref{eq:center-growth-oscillation}.
\end{remark}

\section{Arithmetic rigidity and singular continuous spectrum}
\label{sec:zero}

We first prove arithmetic rigidity for Schr\"odinger cocycles with small potentials.
\begin{proposition}\label{zero:local}
    There is an absolute constant $ c_0>0 $ with the following property. Let $ \beta(\alpha)=0 $, $ 0<r_0<1 $, and $ v\in C^\omega_{r_0}(\T,\R) $ with $ \norm v_{r_0}<c_0r_0^3 $.
    If there exists $ B\in L^2(\T,\SL(2,\R)) $ such that
\begin{equation}\label{eq:local-conj}
 B(x+\alpha)^{-1}S_E^v(x)B(x)=R_\psi
 \quad\text{for almost every }x\in\T,
\end{equation}
    then $ \rho(\alpha,S_E^v)-\psi\in\alpha\Z+\Z $.
\end{proposition}

The advantage of considering small potential is that by Aubry duality we can use almost localization for the long-range operator \eqref{long-range}.
We truncate the dual eigenfunction at a scale between two consecutive resonances. The first resonance gives bounds on the norm and the degree of the approximate conjugacy. The second one gives a bound on the error.
When $ \beta(\alpha)=0 $, the separation of the two resonances implies that the degrees are eventually constant.

Let us first recall the almost localization result of Avila and Jitomirskaya \cite{AJ}.

\subsection*{Almost localization}
Let $ \alpha, \vartheta\in\R $, $ \epsilon_0>0 $. An integer $ n\in\Z $ is an $ \epsilon_0 $-resonance of $ \vartheta\in\R $ if
\begin{equation}\label{eq:resonance}
 \distT{\vartheta-n\alpha}\leq\ee^{-\epsilon_0|n|},
 \qquad
 \distT{\vartheta-n\alpha}
 =\min_{|k|\leq|n|}\distT{\vartheta-k\alpha}.
\end{equation}
For each phase $ \theta $, order the resonances of $ 2\theta $ as $ 0=n_0<|n_1|\leq|n_2|\leq\cdots $. If there are only finitely many, ending at $ n_m $, set $ |n_{m+1}|=\infty $.

\begin{definition}\label{def:almost-localization}
    The family $ \{L_{v,\alpha,\theta}\}_{\theta\in\T} $ is said to be almost localized if there exist constants $ C_0>1 $, $ C_1,\epsilon_0,\epsilon_1>0 $ such that for all $ \theta\in\T $, any generalized solution $ \widehat u=(\widehat u_k)_{k\in\Z} $ to the eigenvalue problem $ L_{v,\alpha,\theta}\widehat u=E\widehat u $ with $ \widehat u_0=1 $ and $ |\widehat u_k|\leq1+|k| $ satisfies
\begin{equation}\label{eq:almost-localization}
 |\widehat u_k|\leq C_1\ee^{-\epsilon_1|k|}
 \qquad\forall\,C_0|n_j|\leq|k|\leq C_0^{-1}|n_{j+1}|,
\end{equation}
    where $ \{n_l\} $ is the set of $ \epsilon_0 $-resonances of $ 2\theta $.
\end{definition}

We will use the following theorem of Avila and Jitomirskaya \cite{AJ}.

\begin{theorem}[{\cite{AJ}}]\label{thm:AJ-almost-localization}
    Let $ \alpha\in\R\setminus\Q $ satisfy $ \beta(\alpha)=0 $. There exists an absolute constant $ c_0>0 $ such that for any given $ 0<h_0<1 $, $ C_0>1 $, there exist $ \epsilon_0=\epsilon_0(h_0)>0 $, $ \epsilon_1=\epsilon_1(h_0,C_0)\in(0,h_0) $ and $ C_1=C_1(\alpha,h_0,C_0)>0 $ such that the following is true: given any $ v\in C^\omega_{h_0}(\T,\R) $ satisfying $ \norm v_{h_0}\leq c_0h_0^3 $, the family
    $ \{L_{v,\alpha,\theta}\}_{\theta\in\T} $ is almost localized with parameters $ C_0 $, $ \epsilon_0 $, $ \epsilon_1 $ and $ C_1 $ in \eqref{eq:almost-localization}.
\end{theorem}

\begin{remark}\label{rem:resonance-separation}
    If the resonance sequence is infinite, $ \beta(\alpha)=0 $ gives
\[
 \ee^{-o(|n_{j+1}|)}
 \leq\distT{(n_{j+1}-n_j)\alpha}
 \leq2\ee^{-\epsilon_0|n_j|}.
\]
Thus, \(|n_j|=o(|n_{j+1}|)\).
\end{remark}

\subsection{Proof of Proposition \ref{zero:local}:}
Suppose that $ B(x+\alpha)^{-1}S_E^v(x)B(x)=R_\psi $ with $ B\in L^2(\T,\SL(2,\R)) $. By dynamical Aubry duality \cite{AJ}, there is a nonzero $ u\in L^2(\T) $ such that
\begin{equation}\label{eq:bloch-data}
 \begin{gathered}
 U(x):=B(x)\mathcal C^{-1}\binom10
=\begin{pmatrix}\ee^{-2\pi\ii\psi}u(x)\\u(x-\alpha)\end{pmatrix},\\
S_E^v(x)U(x)=\ee^{-2\pi\ii\psi}U(x+\alpha).
 \end{gathered}
\end{equation}
Moreover, $ B=(U,\ii\overline U)\mathcal C $, and the normalized Wronskian satisfies
\begin{equation}\label{eq:wronskian}
 W(x):=\ii\det\bigl(U(x),\overline{U(x)}\bigr)=1
 \quad\text{a.e.}
\end{equation}

Let $ \widehat u=(\widehat u_k)_{k\in\Z}\in\ell^2(\Z) $ be the nonzero dual eigenfunction at phase $ \psi $. By shifting and normalizing $ \widehat u $, we may assume that, for some $ \psi_0\in\psi+\alpha\Z $, the corresponding Bloch data satisfy
\begin{equation}\label{eq:zero-recentered-data}
 \begin{gathered}
 L_{v,\alpha,\psi_0}\widehat u=E\widehat u,\qquad
 \widehat u_0=1,\qquad |\widehat u_k|\leq1,\\
 U(x)=\begin{pmatrix}\ee^{-2\pi\ii\psi_0}u(x)\\u(x-\alpha)\end{pmatrix},
 \qquad X=(U,\ii\overline U)\mathcal C,\\
 \det X=\ii\det(U,\overline U)=W_\infty\quad\text{a.e.}
 \end{gathered}
\end{equation}
Here $ W_\infty>0 $ is constant. It suffices to prove the conclusion with $ \psi_0 $ in place of $ \psi $.

Fix $ C_0=2 $. Let $ \{n_j\} $ denote the $ \epsilon_0 $-resonances of $ 2\psi_0 $, with $ \epsilon_0 $ as in Theorem~\ref{thm:AJ-almost-localization}.
We may assume that there are infinitely many resonances. Otherwise, by almost localization, $ \widehat u $ decays exponentially, and hence the conjugacy $B$ is analytic. The conclusion then follows from the covariance of the rotation number.
Set $ n=1+|n_j| $ and $ N=|n_{j+1}| $. Theorem~\ref{thm:AJ-almost-localization} gives
\begin{equation}\label{eq:zero-almost-localization}
 |\widehat u_k|\leq C_1\ee^{-\epsilon_1|k|}
 \qquad 2n\leq|k|\leq N/2.
\end{equation}
Define the truncation
\begin{equation}\label{eq:zero-cutoff}
 M_j=\left\lfloor\frac{N}{16}\right\rfloor,\qquad
 I_j=[-M_j,M_j]\cap\Z,\qquad
 u^{I_j}(x)=\sum_{k\in I_j}\widehat u_k\ee^{-2\pi\ii kx}.
\end{equation}
Set
\[
 U_j(x)=\begin{pmatrix}
       \ee^{-2\pi\ii\psi_0}u^{I_j}(x)\\u^{I_j}(x-\alpha)
       \end{pmatrix},\qquad
 X_j=(U_j,\ii\overline{U_j})\mathcal C.
\]
\begin{lemma}\label{lem:zero-truncation}
    There exist $ 0<r_1<r_0 $ and constants $ c,C>0 $, independent of $j$, such that, for all sufficiently large $j$,
\begin{equation}\label{eq:truncation}
 \norm{U_j}_0\leq Cn,\qquad
 \norm{U_j}_{r_1}\leq C\ee^{Cn}.
\end{equation}
    The same size bounds hold for $ X_j $, and
\begin{equation}\label{eq:zero-frame-defect}
 S_E^vX_j=X_j(\cdot+\alpha)R_{\psi_0}+F_j,
 \qquad \norm{F_j}_{r_1}\leq\ee^{-cN}.
\end{equation}
    Moreover, $ X_j\to X $ in $ L^2(\T) $.
\end{lemma}

\begin{proof}
    Choose a fixed $ r_1>0 $ such that
\(
 2\pi r_1<\frac1{12}\min\{2\pi r_0,\epsilon_1\}.
\)
    By Remark~\ref{rem:resonance-separation}, we have $ n=o(N) $ and hence $ 2n<M_j $. We write
\[
 u^{I_j}(x)
 =\sum_{|k|\leq2n}\widehat u_k\ee^{-2\pi\ii kx}
  +\sum_{2n<|k|\leq M_j}\widehat u_k\ee^{-2\pi\ii kx}.
\]
    In the first sum, the $ 4n+1 $ coefficients are bounded by one. By almost localization, the coefficients in the second sum decay exponentially. Thus on the real axis we have
\[
 \norm{u^{I_j}}_0
 \leq4n+1+C_1\sum_{|k|>2n}\ee^{-\epsilon_1|k|}
 \leq Cn.
\]
    Notice that the second sum is bounded uniformly in $j$. For $ |\operatorname{Im}x|<r_1 $, each Fourier exponential is bounded in modulus by $ \ee^{2\pi r_1|k|} $. Thus we have
\[
 \norm{u^{I_j}}_{r_1}
 \leq(4n+1)\ee^{4\pi r_1n}
   +C_1\sum_{|k|>2n}\ee^{-(\epsilon_1-2\pi r_1)|k|}
 \leq C\ee^{Cn}.
\]
    By definition, the same estimates hold for $ U_j $ and $ X_j $.

    By a direct calculation, we get
\[
 S_E^v(x)U_j(x)-\ee^{-2\pi\ii\psi_0}U_j(x+\alpha)
 =\ee^{-2\pi\ii\psi_0}\binom{r_j(x)}0,
\]
    where
\begin{equation}\label{eq:zero-scalar-error}
 r_j(x)=(E-v(x))u^{I_j}(x)
 -\ee^{-2\pi\ii\psi_0}u^{I_j}(x+\alpha)
 -\ee^{2\pi\ii\psi_0}u^{I_j}(x-\alpha).
\end{equation}
    Write
\[
 r_j(x)=\sum_{k\in\Z}\widehat{(r_j)}_k\ee^{-2\pi\ii kx},
\]
    and set $ \widehat u^{I_j}=\mathbf1_{I_j}\widehat u $. Taking Fourier coefficients in \eqref{eq:zero-scalar-error} and using $ L_{v,\alpha,\psi_0}\widehat u=E\widehat u $, we obtain
\[
 \bigl(\widehat{(r_j)}_k\bigr)_{k\in\Z}
 =(E-L_{v,\alpha,\psi_0})\widehat u^{I_j}
 =[\mathbf1_{I_j},L_{v,\alpha,\psi_0}]\widehat u.
\]
    We divide the row and column indices into three groups, $ k>M_j $, $ k\in I_j $, and $ k<-M_j $, in decreasing order.
    Denote the corresponding blocks of the dual operator by $ L_{ab} $. Then we have
\[
 \mathbf1_{I_j}=\begin{pmatrix}
 0&0&0\\
 0&I_{2M_j+1}&0\\
 0&0&0
 \end{pmatrix},\qquad
 L_{v,\alpha,\psi_0}=\begin{pmatrix}
 L_{11}&L_{12}&L_{13}\\
 L_{12}^*&L_{22}&L_{32}^*\\
 L_{13}^*&L_{32}&L_{33}
 \end{pmatrix}.
\]
    Since $v$ is real, we have $ \widehat v_{-k}=\overline{\widehat v_k} $ and hence the dual operator is self-adjoint. For the commutator and its right boundary block, we have
\[
 [\mathbf1_{I_j},L_{v,\alpha,\psi_0}]
 =\begin{pmatrix}
 0&-L_{12}&0\\
 L_{12}^*&0&L_{32}^*\\
 0&-L_{32}&0
 \end{pmatrix}, \qquad L_{12}=\begin{pmatrix}
 \vdots&\vdots&&\vdots\\
 \widehat v_{-2}&\widehat v_{-3}&\cdots&\widehat v_{-2M_j-2}\\
 \widehat v_{-1}&\widehat v_{-2}&\cdots&\widehat v_{-2M_j-1}
 \end{pmatrix}.
\]
    For the left boundary block we have
\(
 (L_{32})_{m,k}=\overline{(L_{12})_{-m,-k}},
 m<-M_j, k\in I_j.
\)
    In $ L_{12} $, the bottom row corresponds to $ m=M_j+1 $, and the columns to $ k=M_j,\ldots,-M_j $. The entries are $ \widehat v_{k-m} $. Applying the above commutator to $ \widehat u $, we get
\[
 \widehat{(r_j)}_k=
 \begin{cases}
 \displaystyle\quad\sum_{\ell\notin I_j}\widehat v_{\ell-k}\widehat u_\ell,
       & k\in I_j,\\[6pt]
 \displaystyle-\sum_{\ell\in I_j}\widehat v_{\ell-k}\widehat u_\ell,
       & k\notin I_j.
 \end{cases}
\]
    Interchanging $k$ and $ \ell $ in the contribution from $ k\notin I_j $ and using $ |\widehat v_{k-\ell}|=|\widehat v_{\ell-k}| $, we obtain
\[
 \begin{aligned}
 \norm{r_j}_{r_1}
 \leq\sum_{k\in\Z}|\widehat{(r_j)}_k|\ee^{2\pi r_1|k|}\leq\sum_{\substack{k\in I_j, \ell\notin I_j}}
 |\widehat v_{\ell-k}|
 \left(|\widehat u_\ell|\ee^{2\pi r_1|k|}
       +|\widehat u_k|\ee^{2\pi r_1|\ell|}\right).
 \end{aligned}
\]
    Notice that for $ M_j/2\leq|k|\leq3M_j/2 $ we can apply \eqref{eq:zero-almost-localization}. For $ k\in I_j $ and $ \ell\notin I_j $, if $ |\ell-k|<M_j/2 $, then $ M_j/2<|k|\leq M_j $ and $ M_j<|\ell|<3M_j/2 $.
    Using almost localization and $ |\widehat v_{\ell-k}|\leq\norm v_{r_0}\ee^{-2\pi r_0|\ell-k|} $, we obtain
\[
 \begin{aligned}
 |\widehat v_{\ell-k}|\,|\widehat u_\ell|\ee^{2\pi r_1|k|}
 &\leq C\ee^{-(\epsilon_1-2\pi r_1)M_j}
          \ee^{-2\pi r_0|\ell-k|},\\
 |\widehat v_{\ell-k}|\,|\widehat u_k|\ee^{2\pi r_1|\ell|}
 &\leq C\ee^{-(\epsilon_1/2-3\pi r_1)M_j}
          \ee^{-2\pi r_0|\ell-k|}.
 \end{aligned}
\]
    If $ |\ell-k|\geq M_j/2 $, we use $ |\widehat u_k|,|\widehat u_\ell|\leq1 $. Since $ |k|\leq M_j $ and $ |\ell|\leq M_j+|\ell-k| $, we have
\[
 \begin{aligned}
 |\widehat v_{\ell-k}|\,|\widehat u_\ell|\ee^{2\pi r_1|k|}
 &\leq C\ee^{2\pi r_1M_j}\ee^{-2\pi r_0|\ell-k|}\\
 &\leq C\ee^{-(\pi r_0/2-2\pi r_1)M_j}
          \ee^{-\pi r_0|\ell-k|},\\
 |\widehat v_{\ell-k}|\,|\widehat u_k|\ee^{2\pi r_1|\ell|}
 &\leq C\ee^{2\pi r_1M_j}\ee^{-(2\pi r_0-2\pi r_1)|\ell-k|}\\
 &\leq C\ee^{-(\pi r_0/2-3\pi r_1)M_j}
          \ee^{-\pi r_0|\ell-k|}.
 \end{aligned}
\]
    By the choice of $ r_1 $, each weighted term is bounded by $ C\ee^{-cM_j}\ee^{-\pi r_0|\ell-k|} $ in both cases. Hence
\[
 \begin{aligned}
 \norm{r_j}_{r_1}
 \leq C\ee^{-cM_j}
       \sum_{\substack{k\in I_j,\ \ell\notin I_j}}
       \ee^{-\pi r_0|\ell-k|}\leq \frac{2C\ee^{-\pi r_0}}{(1-\ee^{-\pi r_0})^2}
       \ee^{-cM_j}
 \leq\ee^{-cN}.
 \end{aligned}
\]
    Combining the equation for $ U_j $ with its conjugate and multiplying by $ \mathcal C $ gives \eqref{eq:zero-frame-defect}. Since $ M_j\to\infty $ and $ u\in L^2 $, we have $ U_j\to U $, and hence $ X_j\to X $, in $ L^2 $.
\end{proof}

\begin{lemma}\label{lem:zero-normalization}
    For any $ 0<r_2<r_1 $, there exist constants $ c,C>0 $, independent of $j$, such that for all sufficiently large $j$, there is $ B_j\in C^\omega_{r_2}(\T,\SL(2,\R)) $ satisfying
\begin{equation}\label{eq:almost-conj}
 \norm{B_j(\cdot+\alpha)^{-1}S_E^vB_j-R_{\psi_0}}_{r_2}
 \leq\ee^{-cN},
\end{equation}
    with the estimates
\begin{equation}\label{eq:conjugacy-bounds}
 \norm{B_j}_0\leq Cn,\qquad
 \norm{B_j}_{r_2}\leq C\ee^{Cn},
\end{equation}
    and
\begin{equation}\label{eq:degree-bound}
 |\deg B_j|\leq Cn.
\end{equation}
\end{lemma}

\begin{proof}
    Fix $ 0<r_2<r_1 $. Set
\[
 W_j=\ii\det(U_j,\overline{U_j})=\det X_j.
\]
    Since $ X_j\to X $ in $ L^2 $, we have $ W_j\to\det X=W_\infty $ in $ L^1 $. In particular, $ \widehat W_j(0)\to W_\infty>0 $. Taking determinants on both sides in \eqref{eq:zero-frame-defect},
\[
 \norm{W_j-W_j(\cdot+\alpha)}_{r_1}
 \leq C\norm{X_j}_{r_1}\norm{F_j}_{r_1}
       +C\norm{F_j}_{r_1}^2
 \leq\ee^{-c_1N},
\]
    where we use $ n=o(N) $ to absorb $ \ee^{Cn} $. For every $ \eta>0 $, the condition $ \beta(\alpha)=0 $ gives
\[
 |1-\ee^{2\pi\ii k\alpha}|^{-1}
 \leq C_\eta\ee^{\eta|k|}\qquad(k\ne0).
\]
    Taking Fourier coefficients of $ W_j-W_j(\cdot+\alpha) $, it follows that for $ k\ne0 $,
\[
 |1-\ee^{2\pi\ii k\alpha}|\,|\widehat W_j(k)|
 \leq\ee^{-c_1N}\ee^{-2\pi r_1|k|}.
\]
    By the above estimate on the small divisors, we have
\[
 |\widehat W_j(k)|
 \leq C_\eta\ee^{-c_1N}\ee^{-(2\pi r_1-\eta)|k|}.
\]
    Taking $ 0<\eta<2\pi(r_1-r_2) $, we have
\begin{equation}\label{eq:det-flat}
 \begin{aligned}
 \norm{W_j-\widehat W_j(0)}_{r_2}
 &\leq\sum_{k\ne0}|\widehat W_j(k)|\ee^{2\pi r_2|k|}\leq C_\eta\ee^{-c_1N}
       \sum_{k\ne0}\ee^{-[2\pi(r_1-r_2)-\eta]|k|}
 \leq\ee^{-c_2N}.
 \end{aligned}
\end{equation}
    Since the sum is independent of $j$, we can absorb it by taking $ 0<c_2<c_1 $. Thus $ W_j $ maps the strip into the disk of radius $ W_\infty/2 $ centered at $ W_\infty $ for large $j$, and its positive square root extends holomorphically to that strip.
    Define
\[
 B_j=\frac{X_j}{\sqrt{W_j}}.
\]
    Then $ B_j $ is analytic on this strip and has determinant one. The bounds on $ X_j $ and the lower bound on $ W_j $ give \eqref{eq:conjugacy-bounds}.

    By definition, we have
\[
 B_j(x+\alpha)^{-1}S_E^v(x)B_j(x)
 =\sqrt{\frac{W_j(x+\alpha)}{W_j(x)}}
  \left(R_{\psi_0}+X_j(x+\alpha)^{-1}F_j(x)\right).
\]
    Notice that
$\norm{X_j^{-1}}_{r_2}
=\norm{W_j^{-1}\operatorname{adj}X_j}_{r_2}\leq C\ee^{Cn}$.
    Thus by \eqref{eq:det-flat} and $ n=o(N) $, we obtain \eqref{eq:almost-conj}.

    The Fourier-truncation argument in \cite[p.~15, footnote~5]{AvilaARC} gives
\[
 |\deg B_j|
 \leq C(r_2)\bigl(\ln\norm{B_j}_{r_2}\bigr)
 \leq Cn,
\]
    which proves \eqref{eq:degree-bound}.
\end{proof}

Now we apply Lemma~\ref{lem:zero-normalization} and set $ 2\kappa_j=\deg B_j\in 2\Z $. By \eqref{eq:almost-conj}, \eqref{eq:degree-bound}, \eqref{eq:rotation-estimate} and \eqref{eq:covariance-double}, we have
\begin{equation}\label{eq:label-estimate}
 \distT{\rho(\alpha,S_E^v)-\psi_0-\kappa_j\alpha}
 \leq\ee^{-c|n_{j+1}|},\qquad
 |\kappa_j|\leq C(1+|n_j|).
\end{equation}
If $ \kappa_{j+1}\ne\kappa_j $ for infinitely many $j$, the nonzero integers $ k=\kappa_{j+1}-\kappa_j $ satisfy
\[
 |k|\leq C(1+|n_{j+1}|),\qquad
 \distT{k\alpha}\leq2\ee^{-c|n_{j+1}|}.
\]
This contradicts $ \max_{0<|k|\leq M}\ln\distT{k\alpha}^{-1}=o(M) $. Thus $ \kappa_j $ is eventually constant, and letting $ j\to\infty $ in \eqref{eq:label-estimate} gives $ \rho(\alpha,S_E^v)-\psi_0\in\alpha\Z+\Z $.
Since $ \psi_0-\psi\in\alpha\Z $, the conclusion holds for the original phase $ \psi $.
\qed

\subsection{Proof of Theorem~\ref{thm:main}}
If $ A\in C^\omega(\T,\SL(2,\R)) $ is homotopic to the identity and $ L^2 $-reducible to a rotation, then $ L(\alpha,A)=0 $. By \cite[Corollary~14]{AvilaGlobal}, the acceleration vanishes, so $ (\alpha,A) $ is subcritical. By Avila's Almost Reducibility Theorem \cite[Theorem~1]{AvilaKAM}, $ (\alpha,A) $ is almost reducible.
We can therefore apply \cite[Lemma~2.2]{AJHolder} to conjugate $ (\alpha,A) $ to Schr\"odinger form.

\begin{lemma}\cite[Lemma~2.2]{AJHolder}\label{lem:schrodinger-reduction}
    Let $ \alpha\in\R\setminus\Q $. If $ (\alpha,A) $ is almost reducible, then there exists $ h_*>0 $ such that, for every $ \kappa>0 $, there are $ E\in\R $, $ v\in C_{h_*}^\omega(\T,\R) $ with $ \norm v_{h_*}<\kappa $, and $ C\in C_{h_*}^\omega(\T,\PSL(2,\R)) $ satisfying
\begin{equation}\label{eq:schrodingerization}
 C(x+\alpha)^{-1}A(x)C(x)=S_E^v(x).
\end{equation}
\end{lemma}

Apply Lemma~\ref{lem:schrodinger-reduction} with $ r_0=\min\{h_*/2,1/2\} $ and $ \kappa=c_0r_0^3 $. Set
\[
 d=\deg C,\qquad \widetilde\psi=\psi-\frac{d\alpha}{2},\qquad
 \widetilde B(x)=C(x)^{-1}B(x)R_{dx/2}.
\]
Since $ C(x+1)=(-1)^dC(x) $, we have $ \widetilde B\in L^2(\T,\SL(2,\R)) $ and
\[
 \widetilde B(x+\alpha)^{-1}S_E^v(x)\widetilde B(x)=R_{\widetilde\psi}.
\]
Moreover, \eqref{eq:covariance-double} gives
\begin{equation}\label{eq:reduced-label}
 \rho(\alpha,A)-\psi
 =\rho(\alpha,S_E^v)-\widetilde\psi\pmod\Z.
\end{equation}
Proposition~\ref{zero:local} now proves the theorem.
\qed

\subsection{Singular continuous spectrum}
\label{sec:singular-continuous}
\begin{proposition}\label{prop:eigenfunction-drift}
    Let $ \alpha\in\mathrm{DC}_1 $, $ v\in C^\omega(\T,\R) $ and $ E\in\Sigma_{v,\alpha}^{1,+} $. Suppose that $ H_{v,\alpha,\theta} $ has a nonzero $ \ell^2 $ eigenfunction at $E$ and $ 2(\theta-\sigma_E)\notin\alpha\Z+\Z $.
    Then $ (\alpha,\widehat C_E) $ is $ L^2 $-reducible to $ R_\vartheta $ for some
\(
 \vartheta\in
 \bigl\{\theta-\sigma_E,\,-\theta+\sigma_E\bigr\}.
\)
    Moreover,
\begin{equation}\label{eq:drift-rotation-label}
 \rho(\alpha,\widehat C_E)-\vartheta\in\alpha\Z+\Z.
\end{equation}
    In particular,
\begin{equation}\label{eq:drift-phase-label}
 \delta\bigl(\alpha,\rho(\alpha,\widehat C_E)\bigr)
 =\delta\bigl(\alpha,\theta-\sigma_E\bigr).
\end{equation}
\end{proposition}

\begin{proof}
    Let $ \widehat u $ be the eigenfunction and set $ u(x)=\sum_{n\in\Z}\widehat u_n\ee^{2\pi\ii nx}\in L^2(\T) $. By Aubry duality, $ (\ee^{2\pi\ii k\theta}u(x+k\alpha))_{k\in\Z} $ solves the dual equation. Lemma~\ref{lem:center-representation} with $ s=0 $ gives a nonzero $ \mathbf u\in L^2(\T,\C^2) $ satisfying \eqref{eq:center-bloch-dynamics}.
    Since $ \alpha\in\mathrm{DC}_1 $, there is a real analytic $g$ solving
\[
 g(x+\alpha)-g(x)=\rho^E(x)-\sigma_E.
\]
    Thus, setting $ \mathbf w(x)=\ee^{-2\pi\ii g(x)}\mathbf u(x) $ and $ \psi=\theta-\sigma_E $, we obtain
\begin{equation}\label{eq:drift-free-bloch}
 \widehat C_E(x)\mathbf w(x)
 =\ee^{2\pi\ii\psi}\mathbf w(x+\alpha).
\end{equation}

    The Wronskian $ W=\ii\det(\mathbf w,\overline{\mathbf w})\in L^1(\T) $ is invariant under $ x\mapsto x+\alpha $, hence is a real constant. The zero set of $ \mathbf w $ is invariant, so $ \mathbf w\ne0 $ almost everywhere by ergodicity. If $ W=0 $, then $ \overline{\mathbf w}=c\mathbf w $ for some $ c\in L^\infty(\T) $ with $ |c|=1 $. Comparing the Bloch equation with its conjugate gives
\[
 c(x+\alpha)=\ee^{4\pi\ii\psi}c(x).
\]
    Taking Fourier coefficients gives $ 2\psi\in\alpha\Z+\Z $, contradicting the hypothesis. Replacing $ \mathbf w $ by $ \overline{\mathbf w} $ if necessary, we may assume that $ W>0 $ and $ \widehat C_E\mathbf w=\ee^{-2\pi\ii\vartheta}\mathbf w(\cdot+\alpha) $ for some $ \vartheta\in\{\psi,-\psi\} $. Consequently,
\[
 B=\frac{(\mathbf w,\ii\overline{\mathbf w})\mathcal C}{\sqrt W}
 \in L^2(\T,\SL(2,\R)),\qquad
 B(x+\alpha)^{-1}\widehat C_E(x)B(x)=R_\vartheta.
\]
    Since $ \alpha\in\mathrm{DC}_1 $, we have $ \beta(\alpha)=0 $. We apply Theorem~\ref{thm:main} to this periodic $ L^2 $ conjugacy and obtain \eqref{eq:drift-rotation-label}. Since $ \delta $ is invariant under a change of sign and translation by $ \alpha\Z+\Z $, we also obtain \eqref{eq:drift-phase-label}.
\end{proof}

\subsection*{Proof of the sc assertion in Theorem~\ref{thm:phase-drift}}
Suppose that $ E\in\mathcal S_\theta $ is an eigenvalue. By Proposition~\ref{prop:eigenfunction-drift}, $ (\alpha,\widehat C_E) $ is $ L^2 $-reducible to a constant rotation and its rotation number satisfies $ \delta(\alpha,\rho(\alpha,\widehat C_E))>L(E) $, contradicting Theorem~\ref{thm:dual-center-irreducibility}(2).
The absolutely continuous part vanishes on $ \{E:L(E)>0\} $ for every phase by the Ishii--Pastur theorem and phase independence of the essential support of the absolutely continuous spectrum \cite[Theorem~1.5]{LastSimon}.
Hence the spectral measures restricted to $ \mathcal S_\theta $ are purely singular continuous. \qed

\section{Distributional rigidity and Anderson localization}
\label{sec:distributional-regularity}

\subsection{Distributional rigidity}

The following proposition extends \cite[Proposition~9.1]{LWYZCenter} to arbitrary distributional solutions.

\begin{proposition}[Quantization criteria]
    \label{prop:distributional-quantization}
    Let $ \alpha\in\R^d $ be such that $ (1,\alpha) $ is rationally independent, and let $ A\in C^\omega_r(\T^d,\mathrm{GL}(m,\C)) $, where $ r>0 $.
    Suppose that $ 0\neq\mathbf u\in\mathcal D'(\T^d,\C^m) $ satisfies
\[
 A(x)\mathbf u(x)=z\mathbf u(x+\alpha),\qquad z\ne0.
\]
    Then the following hold.
    \begin{enumerate}
        \item Suppose there exist $ B\in C^\omega_r(2\T^d,\mathrm{GL}(m,\C)) $ and a constant $ C\in\mathrm{GL}(m,\C) $ such that
\[
 B(x+\alpha)^{-1}A(x)B(x)=C.
\]
        Then $ \mathbf u\in C^\omega_r(\T^d,\C^m) $ and
\[
 z\in\left\{\lambda\ee^{2\pi\ii\langle k,\alpha\rangle}:
 \lambda\in\sigma(C),\ k\in\Z^d/2\right\}.
\]

        \item Suppose there exist $ \delta_*>0 $, $ n_j\to\infty $, and $ B^j\in C^\omega_r(2\T^d,\mathrm{GL}(m,\C)) $\footnote{If $ B^j $ is $1$-periodic, so is $ (B^j)^{-1}\mathbf u $. Thus we can take $ q_j\in\Z^d $.} such that
\[
 B^j(x+\alpha)^{-1}A(x)B^j(x)=C_j+F^j(x),
\]
        where $ C_j $ are constant normal matrices, with
\[
 \|B^j\|_r+\|(B^j)^{-1}\|_r\leq\ee^{o(n_j)},
 \qquad \|F^j\|_0\leq\ee^{-\delta_*n_j}.
\]
        Then there exist $ q_j\in\Z^d/2 $ with $ |q_j|=o(n_j) $ such that
\[
 \dist\!\left(z\ee^{2\pi\ii\langle q_j,\alpha\rangle},
                    \sigma(C_j)\right)
 \leq\ee^{-\delta_*n_j+o(n_j)}.
\]
    \end{enumerate}
\end{proposition}

\begingroup
\subsection*{Proof of Proposition~\ref{prop:distributional-quantization}}

To prove (1), we regard $ \mathbf u $ as a distribution on $ 2\T^d $ and set $ \mathbf w=B^{-1}\mathbf u\in\mathcal D'(2\T^d,\C^m) $. Then, in the sense of distributions,
\[
 B(x+\alpha)C\mathbf w(x)
 =A(x)B(x)\mathbf w(x)=zB(x+\alpha)\mathbf w(x+\alpha),
\]
so $ C\mathbf w(x)=z\mathbf w(x+\alpha) $. Taking Fourier coefficients gives, for every $ k\in\Z^d/2 $,
\[
 \bigl(C-z\ee^{2\pi\ii\langle k,\alpha\rangle}I_m\bigr)
 \widehat{\mathbf w}_k=0.
\]
It follows that either $ \widehat{\mathbf w}_k=0 $ or $ z\ee^{2\pi\ii\langle k,\alpha\rangle} $ is an eigenvalue of $C$. Since $ \mathbf w\ne0 $, we obtain the desired condition on $z$.
By the assumption on $ \alpha $, at most $m$ of the coefficients $ \widehat{\mathbf w}_k $ are nonzero.
Thus $ \mathbf w $ is a trigonometric polynomial and $ \mathbf u=B\mathbf w\in C^\omega_r(2\T^d,\C^m) $.
Since $ \mathbf u $ is $1$-periodic, it belongs to $ C^\omega_r(\T^d,\C^m) $.

For (2), we take $ s\geq0 $ such that $ \mathbf u\in H^{-s}(\T^d,\C^m) $ and set $ \mathbf w^j=(B^j)^{-1}\mathbf u $ on $ 2\T^d $. By the analytic multiplier estimate, we have
\[
 \|\mathbf w^j\|_{H^{-s}}
 \leq C_{s,r,d}\|(B^j)^{-1}\|_r\|\mathbf u\|_{H^{-s}}
 \leq\ee^{o(n_j)}.
\]
In particular, $\|\widehat{\mathbf w}^j_q\|
\leq\ee^{o(n_j)}(1+|q|)^s$ for $q\in\Z^d/2$.
Fix $ k_0 $ with $ \widehat{\mathbf u}_{k_0}\ne0 $. By Fourier expansion and analyticity of $ B^j $,
\[
 \begin{aligned}
 \widehat{\mathbf u}_{k_0}
 &=\sum_{q\in\Z^d/2}\widehat{B^j}_{k_0-q}
                         \widehat{\mathbf w}^j_q,\\
 \sum_{|q|>K}\|\widehat{B^j}_{k_0-q}\|
                         \|\widehat{\mathbf w}^j_q\|
 &\leq\ee^{o(n_j)}\sum_{|q|>K}(1+|q|)^s\ee^{-2\pi r|q|}
 \leq\ee^{o(n_j)-\pi rK}.
 \end{aligned}
\]
We choose $ K_j=o(n_j) $ such that the tail term tends to zero. It follows that there exists $ q_j\in\Z^d/2 $ such that
\begin{equation}\label{eq:quantization-fourier-mass}
 |q_j|=o(n_j),\qquad
 \|\widehat{\mathbf w}^j_{q_j}\|\geq\ee^{-o(n_j)}.
\end{equation}
The conjugacy identity gives
\[
 \|C_j\|\leq\|(B^j)^{-1}\|_0\|A\|_0\|B^j\|_0+\|F^j\|_0
 \leq\ee^{o(n_j)}.
\]
It also gives $ \|F^j\|_r\leq\ee^{o(n_j)} $. By the three-lines theorem and the analytic multiplier estimate,
\[
 \begin{aligned}
 \|F^j\|_{1/n_j}
 &\leq\|F^j\|_0^{\frac{r-1/n_j}{r}}\|F^j\|_r^{\frac{1/n_j}{r}}
 \leq\ee^{-\delta_*n_j+o(n_j)},\\
 \|F^j\mathbf w^j\|_{H^{-s}}
 &\leq C_{s,d}\left(\sum_{k\in\Z^d/2}
       (1+|k|)^s\ee^{-2\pi|k|/n_j}\right)
       \|F^j\|_{1/n_j}\|\mathbf w^j\|_{H^{-s}}\\
 &\leq C_{s,d}n_j^{s+d}\|F^j\|_{1/n_j}
       \|\mathbf w^j\|_{H^{-s}}
 \leq\ee^{-\delta_*n_j+o(n_j)}.
 \end{aligned}
\]
Taking the corresponding Fourier coefficient on both sides of the conjugated equation, we get
\[
 \begin{aligned}
 \bigl(C_j-z\ee^{2\pi\ii\langle q_j,\alpha\rangle}I_m\bigr)
 \widehat{\mathbf w}^j_{q_j}
 =-\widehat{(F^j\mathbf w^j)}_{q_j},\qquad
 \|\widehat{(F^j\mathbf w^j)}_{q_j}\|
 \leq\ee^{-\delta_*n_j+o(n_j)}.
 \end{aligned}
\]
Since $ C_j $ is normal,
\[
 \dist\!\left(z\ee^{2\pi\ii\langle q_j,\alpha\rangle},\sigma(C_j)\right)
 \|\widehat{\mathbf w}^j_{q_j}\|
 \leq\|\widehat{(F^j\mathbf w^j)}_{q_j}\|.
\]
Thus \eqref{eq:quantization-fourier-mass} proves (2).
\qed
\endgroup

\subsection{Proof of Theorem~\ref{thm:distributional-rigidity}}

If $ (\alpha,A) $ is $ C^\omega $-reducible, one can choose $ B\in C^\omega(2\T,\SL(2,\R)) $ such that $ B(\cdot+\alpha)^{-1}AB=C $. Since $ L(\alpha,C)=L(\alpha,A)=0 $, $C$ is not hyperbolic.
(1) of Proposition~\ref{prop:distributional-quantization} gives analyticity of $ \mathbf u $ and, for some $ \ell\in\Z/2 $,
\[
 \ee^{2\pi\ii(\psi+\ell\alpha)}\in\sigma(C)
 =\{\ee^{\pm2\pi\ii\rho(\alpha,C)}\}.
\]
By \eqref{eq:covariance-double} we have $ 2\rho(\alpha,A)\in\{\pm2\psi\}+\alpha\Z+\Z $, and hence
\[
 \delta(\alpha,\psi)
 =\delta(\alpha,\rho(\alpha,C))
 =\delta(\alpha,\rho(\alpha,A)).
\]

Suppose now that $ (\alpha,A) $ is not $ C^\omega $-reducible. For the moment, we do not put any arithmetic restriction on $\psi$. By \cite[Theorem~1.5]{GYZ}, we have $ \delta(\alpha,\rho(\alpha,A))\geq2\pi h $. Fix $ 0<\varepsilon<1/2 $.
By the Almost Reducibility Theorem \cite{AvilaKAM} and \cite[Proposition~6.2, Lemma~A.1]{LYZExact}, applied on a strip of width sufficiently close to $h$, there exist good degrees $ \ell_j=n_{s_j} $ such that $ |\ell_j|\to\infty $ and $ \widehat\eta_{|\ell_j|},\zeta_{|\ell_j|}\geq(1-\varepsilon)2\pi h $.
Let $ D^j $ be the corresponding conjugacies. On a fixed strip of width $ r>0 $, \cite[Proposition~A.1]{LYZExact} gives
\[
 D^j(x)=\widetilde D^j(x)R_{m_jx/2}\ee^{Y^j(x)},\qquad
 \|\widetilde D^j\|_r\leq\ee^{o(n_j)},\qquad
 \|Y^j\|_r\leq\ee^{-2\pi rn_j^4},
\]
where $ n_j=|m_j|\to\infty $ and $ |m_j-\ell_j|=o(n_j) $.
Set $ P_j(x)=D^j(x)R_{-\ell_jx/2} $. Since $ \deg D^j=\ell_j $ and $ D^j(x+1)=(-1)^{\ell_j}D^j(x) $, $P_j$ is $1$-periodic and has degree zero. Moreover,
\begin{equation}\label{eq:distributional-structured-frame}
 \begin{aligned}
 P_j(x)&=\widetilde D^j(x)
   \exp\bigl(R_{m_jx/2}Y^j(x)R_{-m_jx/2}\bigr)R_{(m_j-\ell_j)x/2},\\
 \|P_j^{\pm1}\|_r
 &\leq\|\widetilde D^j\|_r\ee^{\pi r|m_j-\ell_j|}
       \exp\bigl(\ee^{2\pi rn_j}\|Y^j\|_r\bigr)
 =\ee^{o(n_j)}.
 \end{aligned}
\end{equation}
By the good almost-reducibility estimates and the choice of $ \ell_j $, for some $ \sigma_j\in\{1,-1\} $ and all sufficiently large $j$,
\[
 \|D^j(\cdot+\alpha)^{-1}AD^j-\sigma_jI_2\|_0
 \leq\ee^{-(1-2\varepsilon)2\pi hn_j}.
\]
Write $ R_{t_j}=\sigma_jR_{\ell_j\alpha/2} $. Then
\begin{equation}\label{eq:distributional-near-scalar}
 \begin{aligned}
 P_j(\cdot+\alpha)^{-1}AP_j=R_{t_j}+F^j,\qquad
 \|F^j\|_0&\leq\ee^{-(1-2\varepsilon)2\pi hn_j}.
 \end{aligned}
\end{equation}
Since $ \deg P_j=0 $, by \eqref{eq:covariance-double} and \eqref{eq:rotation-estimate} we have
$ \distT{\rho(\alpha,A)-t_j}\leq\|F^j\|_0 $.
Applying Proposition~\ref{prop:distributional-quantization}(2) with $ C_j=R_{t_j} $, we get $ q_j\in\Z $ with $ |q_j|=o(n_j) $ such that
\begin{equation}\label{eq:integer-phase-quantization}
 \min_{\pm}\distT{\psi+q_j\alpha\pm t}
 \leq\ee^{-(1-2\varepsilon)2\pi hn_j+o(n_j)},
 \qquad t\in\{t_j,\rho(\alpha,A)\}.
\end{equation}
Since $2t_j\equiv\ell_j\alpha\pmod{\Z}$, taking $t=t_j$ gives, for a suitable sign,
\[
 \distT{2\psi+(2q_j\mathbin{\pm}\ell_j)\alpha}
 \leq\ee^{-(1-2\varepsilon)2\pi hn_j+o(n_j)}.
\]
Since $ |2q_j\pm\ell_j|=n_j+o(n_j)\to\infty $, we obtain $ \delta(\alpha,\psi)\geq(1-2\varepsilon)2\pi h $. Letting $ \varepsilon\downarrow0 $, we get $ \delta(\alpha,\psi)\geq2\pi h $, which is a contradiction.
Thus $ (\alpha,A) $ is $ C^\omega $-reducible. The arithmetic assertions follow from the first part of the proof. Arguing as in the proof of Theorem~\ref{thm:sharp-reducibility}(1), with $ 2\pi h $ in place of $ L(E) $, we get an analytic conjugacy on any strip $ 0<2\pi r<2\pi h-\delta(\alpha,\psi) $.
Applying Proposition~\ref{prop:distributional-quantization}(1) on each such strip, we obtain the desired regularity of $ \mathbf u $.
\qed

\subsection{Anderson localization}
\label{sec:drift-localization}

\begin{proposition}
    \label{prop:distributional-bloch}
    Let $ \alpha\in\mathrm{DC}_1 $, $ v\in C^\omega(\T,\R) $ and $ E\in\Sigma_{v,\alpha}^{1,+} $. Assume that $ H_{v,\alpha,\theta} $ admits a nonzero polynomially bounded solution $ \widehat u $ at $E$ and that
\(
 \delta(\alpha,\theta-\sigma_E)<L(E).
\)
    Then for any $ \varepsilon>0 $, there exists $ C=C(E,\varepsilon,\widehat u)>0 $ such that
\begin{equation}\label{eq:distributional-decay}
 |\widehat u_k|\leq C
 \ee^{-\left(L(E)-\delta(\alpha,\theta-\sigma_E)-\varepsilon\right)|k|},
 \qquad k\in\Z.
\end{equation}
\end{proposition}

\begin{proof}
    Set $ u(x)=\sum_k\widehat u_k\ee^{2\pi\ii kx}\in H^{-s}(\T) $ for some $ s>0 $. By Aubry duality and Lemma~\ref{lem:center-representation}, there exists a nonzero $ \mathbf u\in H^{-s}(\T,\C^2) $ satisfying \eqref{eq:center-bloch-dynamics}.
    As in Proposition~\ref{prop:eigenfunction-drift}, choose a real analytic $g$ with $ g(x+\alpha)-g(x)=\rho^E(x)-\sigma_E $. Let $ \mathbf w=\ee^{-2\pi\ii g}\mathbf u $ and $ \psi=\theta-\sigma_E $. Then
\begin{equation}\label{eq:distributional-bloch}
 \widehat C_E(x)\mathbf w(x)=\ee^{2\pi\ii\psi}\mathbf w(x+\alpha).
\end{equation}
    By Proposition~\ref{prop:dual-center}, $ (\alpha,\widehat C_E) $ has maximal subcritical radius $ h(E)=L(E)/(2\pi) $. Since $ \delta(\alpha,\psi)<L(E) $, it follows from Theorem~\ref{thm:distributional-rigidity} that $ \mathbf w\in C^\omega_r(\T,\C^2) $ whenever $ 0<2\pi r<L(E)-\delta(\alpha,\psi) $.
    By \eqref{eq:center-representation} and the definition of $ \mathbf w $, we have $ u(x)=U^E(x,0)\ee^{2\pi\ii g(x)}\mathbf w(x)\in C^\omega_r(\T) $, since $ U^E(\cdot,0) $ and $g$ are analytic on wider strips.
    Since $ |\widehat u_k|\leq\|u\|_r\ee^{-2\pi r|k|} $, we get \eqref{eq:distributional-decay}.
\end{proof}

\subsection*{Proof of the AL assertion in Theorem~\ref{thm:phase-drift}}

By Proposition~\ref{prop:distributional-bloch}, every nonzero polynomially bounded solution at $ E\in\mathcal A_\theta $ decays exponentially. Schnol's theorem now gives pure point spectrum on $ \mathcal A_\theta $, with exponentially decaying eigenfunctions. \qed

\subsection*{Proof of Theorem \ref{thm:ae-localization}}
 By \cite[Theorem~1.1]{HanSchlagIDS}, $ N $ is then H\"older continuous at each $ E\in\Sigma_{v,\alpha}^{+} $.
    Thus we can write $ Z $ as a countable union of sets on each of which
    $ \nu([E-r,E+r])\leq j r^{1/j} $ for $ 0<r<1/j $ and some fixed $ j\in\N $.
    Covering each such set by intervals centered in it with arbitrarily small sum of the $ 1/j $-powers of their lengths, we get $ \nu(Z)=0 $.
    Fix $ E\in\Sigma_{v,\alpha}^{+}\setminus \mathcal Z $ and $ \theta\in\T $.
    Let $ \widehat u $ be a nonzero polynomially bounded solution of
    $ H_{v,\alpha,\theta}\widehat u=E\widehat u $. Put
\[
 u_0(x)=\sum_{n\in\Z}\widehat u_n\ee^{2\pi\ii nx},\qquad
 u_k(x)=\ee^{2\pi\ii k\theta}u_0(x+k\alpha).
\]
    Then $ u\in\ell^\infty(\Z;H^{-s}(\T)) $ for some $ s>0 $ and
    $ (L_{v,\alpha,\cdot}-E)u=0 $ by Aubry duality.

    The assertions on the center frames in Proposition~\ref{prop:dual-center} hold for
    arbitrary acceleration with $ \mathcal J_2 $ replaced by $ \mathcal J_m $.
    Arguing as in the proof of Lemma~\ref{lem:center-representation}, we get
    a nonzero $ \mathbf u\in H^{-s}(\T,\C^m) $ such that
\[
 u_0(x)=U^E(x,0)\mathbf u(x),\qquad
 M_E(x)\mathbf u(x)=\ee^{2\pi\ii\theta}\mathbf u(x+\alpha).
\]
    By \eqref{eq:ae-center-reducibility} and Proposition~\ref{prop:distributional-quantization}(1),
    $ \mathbf u $ is analytic. Thus $ u_0 $ is analytic and $ \widehat u $ decays exponentially.

    Finally, by the definition of $ \nu $ and phase covariance, for every $ n\in\Z $,
\[
 \int_\T\|\mathbf1_{\mathcal Z}(H_{v,\alpha,\theta})\delta_n\|^2\dd\theta=\nu(\mathcal Z)=0.
\]
    Thus $ \mathbf1_{\mathcal Z}(H_{v,\alpha,\theta})=0 $ for almost every $ \theta $.
    The result now follows from Schnol's theorem as in Section~\ref{sec:drift-localization}.\qed

\section{Proof of Theorem~\ref{thm:gap-decay}}
\label{sec:gap-decay}

We comment that the global Type~I hypothesis in the supercritical
Dry Ten Martini theorem \cite[Theorem~1.3]{LXZ} can be localized by
a bootstrap argument. We explain this in the present Diophantine case.
Suppose that $ G_k $ is collapsed at $ E_0=E_k^-=E_k^+\in\Sigma_{v,\alpha}^{1,+} $. Choose a small compact interval $ \I $ containing $ E_0 $ in its interior, with both endpoints in the spectrum, such that all energies in $ \I $ are Type I and have positive Lyapunov exponent.

We claim that $ \I $ contains an open gap. Otherwise $ \I $ is contained in the spectrum and hence the IDS is strictly increasing on this interval. By the relation between the IDS and the rotation number slightly before \cite[Lemma~9.5]{LXZ}, we can find an energy in $ \I $ such that the center rotation number is resonant. At this energy the center cocycle is analytically reducible to a parabolic constant. Then by the duality argument in \cite[Lemma~9.6]{LXZ}
and the cone argument in \cite[Proposition~9.13]{LXZ}, we get an interval in $ \I $ of length at least $ \ee^{-o(d)} $ disjoint from $ \Sigma_{v_d,\alpha} $. Here we do not need to know the label of the gap.
Since the Hausdorff distance between $ \Sigma_{v_d,\alpha} $ and $ \Sigma_{v,\alpha} $ is at most $ \|v-v_d\|_0=O(\ee^{-\kappa d}) $, there is a subinterval of positive length disjoint from $ \Sigma_{v,\alpha} $, a contradiction. If the potential is a trigonometric polynomial, we can apply the cone argument directly.

Now we can apply \cite[Lemma~9.5]{LXZ} to determine the arithmetic shift. It follows that the center rotation number at $ E_0 $ is resonant. Then arguing as in \cite[Proposition~9.13]{LXZ} with this $k$, we get that $ G_k $ is open, a contradiction.

Now we prove the second assertion. By the first assertion and the stability of the Type I condition, the gaps in the given sequence are open for all sufficiently large $j$.
Let $ E_j=E_{k_j}^+ $. We first estimate the parabolic coefficients $ c_j $ from above and below. By \cite[Theorem~9.2, Proposition~9.3]{LXZ} and Remark~\ref{rem:uniform-growth} applied to $ S_t^{v_d} $, we can apply Proposition~\ref{prop:beta-zero} uniformly in a small neighborhood of $E$.
Fix $ 0<r<r'<h(E) $ sufficiently small so that both strips lie in the common strip of analyticity. For any sufficiently small $ \varepsilon>0 $, we take a compact interval $ \I $ around $E$ in this neighborhood and $ \widetilde h $ such that
\(
 2\pi r'<L(E)-\varepsilon<2\pi\widetilde h<\inf_{t\in\I}L(t)
\). 
Note that $ r,r' $ and the constants in Proposition~\ref{prop:beta-zero} are fixed as $ \varepsilon\downarrow0 $.

By \cite[Theorem~8]{AvilaKAM}, on the strip of width $ \widetilde h $ we can analytically conjugate $ \widehat C_E $ sufficiently close to a constant rotation in the norm $ \|\cdot\|_{\widetilde h} $.
We fix this conjugacy. By continuity in the energy, the same conjugacy works for $ \widehat C_{E_j} $ in the same norm for all sufficiently large $j$.
Thus we can apply the local KAM scheme in \cite[Proposition~3.2]{GYZ} with initial strip width $ \widetilde h $ and final strip width $ (L(E)-\varepsilon)/(2\pi) $.
We then compose these conjugacies with the first one. Note that the norm of the first conjugacy is independent of $j$.

Since $ E_{k_j}^\pm\to E $, the interval $ \I $ contains one of these open gaps. Thus by \cite[Lemma~9.5]{LXZ} and gap labelling, in our normalization $ \rho(\alpha,R_t)=t $ we have
\[
 2\rho(\alpha,\widehat C_{E_j})
 \equiv(\ell-k_j)\alpha\pmod\Z
\]
for a fixed integer $ \ell $. Set $ n_j=|\ell-k_j| $. Since $ \ell $ is fixed, we have $ n_j=|k_j|+O(1) $ as $ j\to\infty $. Since $ \alpha\in\mathrm{DC}_1 $, the KAM scheme has a last resonance at each $ E_j $.
We write the estimates in \cite[Proposition~3.2]{GYZ} for this last resonance in terms of $ n_j $, as in the proof of \cite[Corollary~8.1]{GYZ}.
After a constant orthogonal change of coordinates, we have
\begin{equation}\label{eq:gap-parabolic-reduction}
 B_j(x+\alpha)^{-1}\widehat C_{E_j}(x)B_j(x)
 =\sigma_j\begin{pmatrix}1&c_j\\0&1\end{pmatrix},
 \qquad \sigma_j\in\{1,-1\},
\end{equation}
with
\begin{equation}\label{eq:gap-terminal-bounds}
 \begin{gathered}
 \|B_j\|_0\leq Cn_j^C,\qquad
 \|B_j\|_r\leq Cn_j^C\ee^{(\pi r+\varepsilon)n_j},\qquad
 |c_j|\leq C\ee^{-(L(E)-2\varepsilon)n_j}.
 \end{gathered}
\end{equation}
Here $C$ is independent of  $ \varepsilon $ and $ j>j_0(\varepsilon) $.

To prove the lower bound we use Proposition~\ref{prop:beta-zero}. Fix $ C>0 $ sufficiently large. Suppose that $ |c_j|<\ee^{-(L(E_j)+C\varepsilon)n_j} $ along a subsequence.
Let $ U_d=U^{E_j,d}B_j $. For each such index we take $d$ sufficiently large so that the truncation error after conjugation is smaller than $ \ee^{-(L(E_j)+C\varepsilon)n_j} $. We absorb $ \sigma_j $ into the scalar phase $ \rho $ and, if necessary, make $ U_d $ periodic as in the proof of Corollary~\ref{cor:dual-center-good}. By \eqref{eq:gap-parabolic-reduction}--\eqref{eq:gap-terminal-bounds}, we have
\[
 \begin{aligned}
 \tnorm{U_d}_0^\eta&\leq\ee^{2\varepsilon n_j},\qquad
 \tnorm{U_d}_r^\eta\leq\ee^{(\pi r+2\varepsilon)n_j},\\
 \tnorm{L^{E_j,d}U_d
       -\ee^{2\pi\ii\rho}U_d(\cdot+\alpha)}_r^\eta
 &\leq\ee^{(\pi r+2\varepsilon)n_j}
       \ee^{-(L(E_j)+C\varepsilon)n_j}.
 \end{aligned}
\]
Here $ \|\rho\|_{r'} $ is uniformly bounded. For large $j$, the product of the fixed phase factors and the polynomial factors is bounded by $ \ee^{\varepsilon n_j} $. For $C$ sufficiently large, the above estimates contradict
Proposition~\ref{prop:beta-zero} with $ \delta_*=2\varepsilon $.
By these estimates and the continuity of $L$, we get for all sufficiently large $j$
\begin{equation}\label{eq:gap-coefficient-rate}
 \ee^{-(L(E)+C\varepsilon)n_j}\leq |c_j|
 \leq\ee^{-(L(E)-C\varepsilon)n_j},
\end{equation}
where $C$ is independent of $ \varepsilon $.

Now we compare $ |c_j| $ with the length of the gap. We choose the energy-dependent center coordinates as in \cite[Proposition~9.3]{LXZ}. At $ E_j $ we take the same center frame as above.
We will choose $ M>0 $ later. Let $ d_j $ be the largest integer at most $ \lceil Mn_j\rceil $ with $ \widehat v_{d_j}\ne0 $. Then $ v_{d_j}=v_{\lceil Mn_j\rceil} $. Write $ E_j^{d_j}=E_{k_j}^+(v_{d_j},\alpha) $ and set
\[
 R_j=B_j(\cdot+\alpha)^{-1}
 \bigl(\widehat C^{E_j^{d_j},d_j}-\widehat C_{E_j}\bigr)B_j.
\]
By \cite[Lemma~9.1]{LXZ}, $ |E_j^{d_j}-E_j|\leq\|v-v_{d_j}\|_0 $. By \cite[Proposition~9.3, (H3)--(H4)]{LXZ} and the exponential decay of the Fourier coefficients, we can fix $ 0<\gamma<h_1 $ and $ \kappa>0 $ and choose $M$ so that $ \kappa M>L(E)+C\varepsilon+2 $. For all sufficiently large $j$, we have
\[
 \|R_j\|_0
 \leq C\|B_j\|_0^2\|v-v_{\lceil Mn_j\rceil}\|_{h_1-\gamma}
 \leq Cn_j^C\ee^{-\kappa Mn_j}
 \leq |c_j|\ee^{-n_j}.
\]
Here the last inequality follows from the lower bound in \eqref{eq:gap-coefficient-rate}. Since $ d_j=O(n_j) $, we have $ |c_j|\ee^{o(n_j)}\ll\ee^{-\sqrt{d_j}} $. Thus the energies we consider below are all in the interval given by \cite[Proposition~9.3]{LXZ}.
Then by the same cone argument as in \cite[Proposition~9.13]{LXZ}, we get
\begin{equation}\label{eq:gap-length-lower}
 |G_{k_j}(v,\alpha)|\geq C^{-1}|c_j|\|B_j\|_0^{-2}
 \geq |c_j|\ee^{-o(n_j)}.
\end{equation}

For the upper bound, we use the notation in \cite[Section~9.3]{LXZ} and put
\[
 M^{E,d,j}(x)=B_j(x+\alpha)^{-1}\widehat C^{E,d}(x)B_j(x),
 \qquad \mathcal D_j=D\|B_j\|_0^2,
\]
where $ D>0 $ is a uniform constant. Here we omit the mesh parameters in the center coordinates. We denote by $ \phi[M](\Lambda) $ the lifted angular displacement of the projective action. We take the lift so that the rotation number is zero on this gap.
At $ E_j^{d_j} $ we have
\[
 \sup_{x,\Lambda}
 \bigl|\phi[M^{E_j^{d_j},d_j,j}_{2d_j}(x)](\Lambda)\bigr|
 \leq Cd_j|c_j|,
\]
since the constant part of this iterate is
$ \bigl(\begin{smallmatrix}1&2d_jc_j\\0&1\end{smallmatrix}\bigr) $
and the truncation error in this iterate is of smaller order by the above estimate. By \cite[Lemma~9.11, (9.19)]{LXZ}, for any energy in the above interval we have
\[
 -\partial_E\phi[M^{E,d_j,j}_{2d_j}(x)](\Lambda)
 \geq\ee^{-o(d_j)}\mathcal D_j^{-1}=\ee^{-o(n_j)}.
\]
The center coordinates are continuous in $E$ and analytic except at finitely many points. We can integrate the above estimate on each interval of analyticity and then take the sum.
Thus, for $\delta_j=Cd_j|c_j|\ee^{o(d_j)}\mathcal D_j
=|c_j|\ee^{o(n_j)}$ with $C$ sufficiently large,
\[
 \phi[M^{E_j^{d_j}-\delta_j,d_j,j}_{2d_j}(x)](\Lambda)
 \geq-Cd_j|c_j|+
       \delta_j\ee^{-o(d_j)}\mathcal D_j^{-1}>0
\]
uniformly in $ x,\Lambda $. Note that we are still in the above interval since $ \delta_j\ll\ee^{-\sqrt{d_j}} $. Iterating the above inequality, we get that the lifted rotation number is strictly positive.
Thus $ E_j^{d_j}-\delta_j $ does not belong to this gap. Hence $ |G_{k_j}(v_{d_j},\alpha)|\leq\delta_j $. Each of the two endpoints changes by at most $ \|v-v_{d_j}\|_0 $ by \cite[Lemma~9.1]{LXZ}. It follows that
\begin{equation}\label{eq:gap-length-upper}
 |G_{k_j}(v,\alpha)|\leq |c_j|\ee^{o(n_j)}.
\end{equation}
If $v$ is a trigonometric polynomial, the proof is the same. For this case, both the transfer dimension and the monotonicity constants are fixed. Note that all the subexponential estimates are uniform as $ E_j\to E $, by the uniform estimates on the center and on the growth of the transfer matrices.

We combine \eqref{eq:gap-coefficient-rate}, \eqref{eq:gap-length-lower} and \eqref{eq:gap-length-upper}. Since $ n_j/|k_j|\to1 $, letting $ \varepsilon\downarrow0 $ we get
\[
 \lim_{j\to\infty}-\frac{\ln|G_{k_j}|}{|k_j|}=L(E). 
\]

\begingroup
\section{Proof of Theorem~\ref{thm:ids-quantization}}
Fix the center frame and the decomposition as in the statement (see Remark~\ref{rem:center-energy-holomorphy}). Take a continuous real lift $ \rho_E $ of $ \rho(\alpha,\widehat C_E) $ on $ \mathrm I $.
As in Section~\ref{sec:gap-decay}, the interval $ \mathrm I $ contains an open gap. Thus by \cite[Lemma~9.5]{LXZ} and continuity, in our normalization $ \rho(\alpha,R_t)=t $ we have
\[
 2\rho_E=2r(E)+\ell\alpha+b
\]
for some fixed $ \ell,b\in\Z $ and all $ E\in\mathrm I $.
Take $ \tau(\mathrm I) $ in $ \Lambda_\alpha $ such that $ \tau(\mathrm I)\equiv(\ell\alpha+b)/2 $ modulo $ \Gamma_\alpha $.
Put $\psi=\theta-\sigma_E$. Since $2\tau(\mathrm I)\in\Gamma_\alpha$, we have
\begin{equation}\label{eq:local-ids-label}
 E\in\mathcal Q_{\theta+\tau(\mathrm I)}
 \quad\Longleftrightarrow\quad
 \psi\in\{\pm\rho_E\}+\Gamma_\alpha,
 \qquad E\in\Sigma_{\mathrm I}.
\end{equation}

We first prove (2). Fix $ E\in\Sigma_{\mathrm I} $ and let $ A=\widehat C_E $.
By Aubry duality and Lemma~\ref{lem:center-representation},
$E$ is an eigenvalue of $ H_{v,\alpha,\theta} $ if and only if there exists a nonzero $ \mathbf u\in L^2(\T,\C^2) $ satisfying \eqref{eq:center-bloch-dynamics}.
Since $ \alpha\in\mathrm{DC}_1 $, we can take a real analytic $ g $ such that $ g(x+\alpha)-g(x)=\rho^E(x)-\sigma_E $.
Put $ \mathbf w=\ee^{-2\pi\ii g}\mathbf u $. Then \eqref{eq:center-bloch-dynamics} is equivalent to
\begin{equation}\label{eq:ids-bloch}
 A(x)\mathbf w(x)=\ee^{2\pi\ii\psi}\mathbf w(x+\alpha).
\end{equation}
Suppose now that $E$ is an eigenvalue at phase $ \theta $. By \eqref{eq:local-ids-label}, we only need to show that $ \psi\in\{\pm\rho_E\}+\Gamma_\alpha $.
If $ 2\psi\notin\Gamma_\alpha $, this follows from Proposition~\ref{prop:eigenfunction-drift}.
We may thus assume that $ 2\psi=m\alpha+j $ with $ m,j\in\Z $.
Since $ \alpha\in\mathrm{DC}_1 $, we have $ \delta(\alpha,\psi)=0 $. Thus by Theorem~\ref{thm:distributional-rigidity}, $ \mathbf w $ is analytic.
Take $ v_0 $ to be either the real or the imaginary part of $ \ee^{\pi\ii mx}\mathbf w(x) $ so that $ v_0\not\equiv0 $. Then we have
\[
 v_0(x+1)=(-1)^m v_0(x),\qquad
 A(x)v_0(x)=(-1)^j v_0(x+\alpha).
\]
By minimality on $ 2\T $, we have $ v_0(x)\ne0 $ for all $x$.
Take $ B(x)\in\SO(2,\R) $ with first column $ v_0(x)/|v_0(x)| $. Since $ B(x+1)=(-1)^m B(x) $, we have $ d\equiv m\pmod 2 $, where $ d=\deg B $.
Note that $ B(x+\alpha)^{-1}A(x)B(x) $ is upper triangular and both diagonal entries have sign $ (-1)^j $. Thus its rotation number is $ j/2 $ modulo $ \Z $. By \eqref{eq:covariance-double}, we have
$ \rho_E-\psi\equiv (d-m)\alpha/2\pmod{\Z} $, and hence $ \rho_E-\psi\in\Gamma_\alpha $.
This proves the inclusion in (2).

Conversely, let $ E\in\mathcal Q_{\theta+\tau(\mathrm I)}\cap\mathcal A_\theta $. By \eqref{eq:local-ids-label}, we have $ \delta(\alpha,\rho_E)=\delta(\alpha,\psi)<L(E) $.
By Theorem~\ref{thm:sharp-reducibility}(1), we can take an analytic $B$ on $ 2\T $ such that $ AB=B(\cdot+\alpha)C $ with $C$ constant. Since $ L(\alpha,C)=0 $, we can take an eigenvector $e$ of $C$ with eigenvalue $ \lambda $ of modulus one.
Put $f=Be$. If $f(x)+f(x+1)\not\equiv0$, this sum is a $1$-periodic Bloch solution with multiplier $\lambda$. Otherwise $\ee^{\pi\ii x}f(x)$ is a $1$-periodic Bloch solution with multiplier $\lambda\ee^{-\pi\ii\alpha}$.
Thus $E$ is an eigenvalue for some phase.
By what we proved above, the corresponding Bloch phase belongs to $\{\pm\rho_E\}+\Gamma_\alpha$.
Taking the complex conjugate if necessary and multiplying by $\ee^{2\pi\ii kx}$ for some $k\in\Z$, we get a nonzero $1$-periodic solution of \eqref{eq:ids-bloch} for the given $\psi$.
This proves \eqref{eq:ids-localized-quantization}.

As for (1), by Schnol's theorem, for $ \mu_\theta $-almost every $ E\in\Sigma_{\mathrm I} $ there is a nonzero polynomially bounded solution of $ H_{v,\alpha,\theta}\widehat u=E\widehat u $.
Arguing as in the proof of Proposition~\ref{prop:distributional-bloch}, we get a nonzero distributional solution of \eqref{eq:ids-bloch}.
If $ (\alpha,A) $ is $ C^\omega $-reducible, then by Proposition~\ref{prop:distributional-quantization}(1) this solution is analytic. Thus $E$ is an eigenvalue at phase $\theta$ and by (2) we have $ E\in\mathcal Q_{\theta+\tau(\mathrm I)} $.

Suppose now that $ (\alpha,A) $ is not $ C^\omega $-reducible. Take $t=\rho_E$, $h=h(E)$ and $\varepsilon=1/4$ in \eqref{eq:integer-phase-quantization}. If the integers $q_j$ have a bounded subsequence, then $\psi\in\{\pm\rho_E\}+\Gamma_\alpha$, and hence $E\in\mathcal Q_{\theta+\tau(\mathrm I)}$.
Otherwise $ |q_j|\to\infty $ and $ n_j/|q_j|\to\infty $.
Note that for each sign, replacing $ \pm\rho_E $ by $ \tau(\mathrm I)\pm r(E) $ modulo $ \Gamma_\alpha $ only changes $ q_j $ by a fixed integer.
Since the right-hand side of \eqref{eq:integer-phase-quantization} is exponentially small in $n_j$, we get $ E\in\mathcal R_{\theta+\tau(\mathrm I)} $.
\qed
\endgroup

\appendix

\section{Sharp dimension-free Aubry duality}
\label{app:sharp-duality}
\begin{proposition}
    \label{prop:beta-zero}
    Let $ \alpha\in\R\setminus\mathbb Q $ with $ \beta(\alpha)=0 $. Fix $ 0<\eta< h_1 $. For every $ K>0 $ and fixed widths $ 0<r<r'<h(E)=L(E)/(2\pi) $, there exists $ C>0 $ such that, for every sufficiently small $ \delta_*>0 $, there exists $ n_*>0 $ with the following property.
    Let $ n\in\Z $ satisfy $ |n|>n_* $. Then there exist no $ \rho\in C^\omega_{r'}(\T,\R) $ with $ \norm{\rho}_{r'}\le K $ and
$U_d\in C^\omega_{r}
                  (\T,\mathrm{HSp}(2d,2,\psi_d,\omega_1))$
    such that
\begin{equation}\label{eq:beta-zero-norm}
 \begin{aligned}
\tnorm{U_d}_{0}^\eta
 \le \eh^{\delta_*|n|},\qquad
 \tnorm{U_d}_{r}^\eta
\le \eh^{(\pi r+\delta_*)|n|}.
 \end{aligned}
\end{equation}
\begin{equation}\label{eq:beta-zero-defect}
 \begin{aligned}
 \tnorm{L^{E,d}(\cdot)U_d(\cdot)
       -U_d(\cdot+\alpha)(\eh^{2\pi i\rho(\cdot)}I_2)}_{r}^\eta\le \eh^{(\pi r+\delta_*)|n|}
       \eh^{[-2\pi h(E)-C\delta_*]|n|}.
 \end{aligned}
\end{equation}
\end{proposition}

\begin{proof}
    In all subsequent arguments, $ o(|n|) $ terms are uniform in the truncation dimension $d$ and in phases satisfying $ \norm{\rho}_{r'}\le K $, with $ K,r,r' $ fixed.
    The small exponential losses below can be made arbitrarily small by first choosing $ \delta_* $ sufficiently small and then taking $ |n| $ sufficiently large.
    Suppose by contradiction that for some $n$ and $E$ as above, there exist $ \rho $ and $ U_d $ satisfying \eqref{eq:beta-zero-norm}--\eqref{eq:beta-zero-defect}.
    Let $ u_+^d(\cdot,x) $ and $ u_-^d(\cdot,x) $ denote the first and second columns of $ U_d(x) $, respectively. Then
\[
 \tnorm{L^{E,d}(\cdot)u_\pm^d(\cdot)
       -\eh^{2\pi i\rho(\cdot)}u_\pm^d(\cdot+\alpha)}_{r}^\eta
 \le
 \eh^{[\pi r-2\pi h(E)-C\delta_*+O(\delta_*)]|n|}.
\]

    Since $ \beta(\alpha)=0 $ and $ r<r' $, the cohomological equation has a real analytic solution satisfying
\[
 \psi(x+\alpha)-\psi(x)=\rho(x)-\widehat\rho_0,
 \qquad \norm{\psi}_{r}
       \le C_{\alpha,r'-r}\norm{\rho}_{r'}.
\]
    Here $ \widehat\rho_0=\int_\T\rho(x)\dd x $. Note that $ r'-r>0 $ is fixed independently of $n$ and $d$.

    Put $ \overline U_d(x)=\eh^{2\pi i\psi(x)}U_d(x) $ and denote its columns by $ \bar u_\pm^d(k,x)=\eh^{2\pi i\psi(x)}u_\pm^d(k,x) $. Since the change of coordinates is bounded on the strip, we obtain
\begin{equation}\label{eq:beta-zero-budgets}
 \begin{aligned}
 &\tnorm{\overline U_d}_{0}^\eta\le \eh^{\delta_*|n|},\qquad
 \tnorm{\overline U_d}_{r}^\eta
 \le \eh^{(\pi r+\delta_*+o(1))|n|},\\
 &\tnorm{L^{E,d}\overline U_d
 -\overline U_d(\cdot+\alpha)\eh^{2\pi i\widehat\rho_0}I_2}_{r}^\eta
 \le
 \eh^{[\pi r-2\pi h(E)-C\delta_*+O(\delta_*)+o(1)]|n|}.
 \end{aligned}
\end{equation}

    By the structure of $ L^{E,d} $ and the definition of the weighted norm, this gives component-wise error bounds:
\begin{equation}\label{eq:beta-zero-shift-rows}
 \begin{aligned}
 \norm{\bar u_\pm^d(k+1,x)
       -\eh^{2\pi i\widehat\rho_0}
                          \bar u_\pm^d(k,x+\alpha)}
       _{r}
 \le \eh^{2\pi\eta|k|}
 \eh^{[\pi r-2\pi h(E)-C\delta_*+O(\delta_*)+o(1)]|n|},\quad -d\le k\le d-2,
 \end{aligned}
\end{equation}
    while for the top component $ k=d-1 $, we have
\begin{equation}\label{eq:beta-zero-top-row}
 \left\|
 \begin{aligned}
 &(E-2\cos2\pi x)\bar u_\pm^d(0,x)
       -\sum_{j=-d}^{d-1}\widehat v_j\bar u_\pm^d(j,x)\\
 &\qquad-\widehat v_d\eh^{2\pi i\widehat\rho_0}
                    \bar u_\pm^d(d-1,x+\alpha)
 \end{aligned}
 \right\|_{r}
 \le |\widehat v_d|\eh^{2\pi\eta(d-1)}
 \eh^{[\pi r-2\pi h(E)-C\delta_*+O(\delta_*)+o(1)]|n|}.
\end{equation}

    Using a telescoping sum on the shift error bounds, we relate all components of $ \bar u_\pm^d $ to the 0-th component: for all $ m\in\{-d,\ldots,d-1\} $,
\begin{equation}\label{eq:beta-zero-reconstruction}
 \begin{aligned}
 \norm{\bar u_\pm^d(m,x)
 -\eh^{2\pi i\widehat\rho_0m}
                   \bar u_\pm^d(0,x+m\alpha)}
                   _{r}\le
 \left(\sum_{j=0}^{|m|-1}\eh^{2\pi\eta|j|}\right)
 \eh^{[\pi r-2\pi h(E)-C\delta_*+O(\delta_*)+o(1)]|n|}.
 \end{aligned}
\end{equation}

    Substituting the component relation \eqref{eq:beta-zero-reconstruction} into \eqref{eq:beta-zero-top-row}, we derive the reduced equation for the 0-th component:
\begin{equation}\label{eq:beta-zero-scalar}
 \begin{aligned}
 &\left\|(E-2\cos2\pi x)\bar u_\pm^d(0,x)
       -\sum_{m=-d}^d\widehat v_m
           \eh^{2\pi i\widehat\rho_0m}
                 \bar u_\pm^d(0,x+m\alpha)\right\|
                 _{r}\\
 &\qquad\le
 \sum_{m=-d}^d|\widehat v_m|
       \left(\sum_{j=0}^{|m|-1}\eh^{2\pi\eta j}\right)
 \eh^{[\pi r-2\pi h(E)-C\delta_*+O(\delta_*)+o(1)]|n|}\le
 \eh^{[\pi r-2\pi h(E)-C\delta_*+O(\delta_*)+o(1)]|n|},
 \end{aligned}
\end{equation}
    where the sum is bounded independently of $d$ (using the analytic decay of $v$ and $ \eta\ll h_1 $).
    \begin{lemma}\label{lem:beta-zero-l2}
$\norm{u_+^d(0,\cdot)}_{L^2(\T)}
\ge \eh^{-(\delta_*+o(1))|n|}$, uniformly in the truncation $d$.
    \end{lemma}
    \begin{proof}
        As in \cite[Lemma 7.5]{LXZ}, but using \eqref{eq:beta-zero-budgets} and \eqref{eq:beta-zero-reconstruction}.
    \end{proof}

    Consider the Fourier series of the 0-th component:
\[
 \bar u_\pm^d(0,x)
  =\sum_{k\in\Z}\widehat{(\bar u_\pm^d(0))}_k\eh^{2\pi ikx}.
\]
    From the reduced spectral equation, we get the Fourier space recurrence:
\[
 \left|
 \begin{aligned}
 (E-v_d(k\alpha+&\widehat\rho_0))
                \widehat{(\bar u_\pm^d(0))}_k
       \\
 &-\big(\widehat{(\bar u_\pm^d(0))}_{k+1}
             +\widehat{(\bar u_\pm^d(0))}_{k-1}\big)
 \end{aligned}
 \right|
 \le
 \eh^{[\pi r-2\pi h(E)-C\delta_*+O(\delta_*)+o(1)]|n|-2\pi r|k|},
\]
    where $ v_d(x)=\sum_{m=-d}^d\widehat v_m\eh^{2\pi imx} $. Define the Fourier coefficient vectors:
\[
 \mathbf U_k^\pm=
 \binom{\widehat{(\bar u_\pm^d(0))}_k}
       {\widehat{(\bar u_\pm^d(0))}_{k-1}},\qquad
 \mathbf U_k=(\mathbf U_k^+\ \mathbf U_k^-)\in\C^{2\times2}.
\]
    Then the recurrence becomes:
\begin{align}
 \norm{\mathbf U_k^\pm}
 &\le
 \eh^{(\pi r+\delta_*+o(1))|n|-2\pi r|k|},
 \label{eq:beta-zero-fourier}\\
 \norm{\mathbb A(k\alpha+\widehat\rho_0)\mathbf U_k^\pm
                       -\mathbf U_{k+1}^\pm}
 &\le
 \eh^{[\pi r-2\pi h(E)-C\delta_*+O(\delta_*)+o(1)]|n|-2\pi r|k|},
 \label{eq:beta-zero-fourier-recurrence}
\end{align}
    where the transfer matrix is
    $ \mathbb A(x)=\bigl(\begin{smallmatrix}E-v_d(x)&-1\\1&0\end{smallmatrix}\bigr) $.

    By Parseval's identity and Lemma~\ref{lem:beta-zero-l2}:
\[
 \begin{aligned}
 \sum_{k\in\Z}\norm{\mathbf U_k^\pm}^2
 =2\int_\T|\bar u_\pm^d(0,x)|^2\,dx=2\int_\T|u_\pm^d(0,x)|^2\,dx
\ge\eh^{-(2\delta_*+o(1))|n|}.
 \end{aligned}
\]
    Take
\[
 J=\left\lceil\left(\frac12+O(\delta_*)\right)|n|\right\rceil,
\]
    with a sufficiently large positive implicit constant. By \eqref{eq:beta-zero-fourier} and \eqref{eq:beta-zero-budgets},
\[
 \begin{aligned}
 \sum_{|k|>J}\norm{\mathbf U_k^\pm}^2
 \le\eh^{(2\pi r+2\delta_*+o(1))|n|}
             \frac{2\eh^{-4\pi r(J+1)}}{1-\eh^{-4\pi r}}\le\eh^{[-4\delta_*+o(1)]|n|}
   =o\!\left(\eh^{-(2\delta_*+o(1))|n|}\right).
 \end{aligned}
\]
    Thus there exist $ k_\pm $ with $ |k_\pm|\le J $ such that

\[
 \norm{\mathbf U_{k_\pm}^\pm}
            \ge\eh^{-(\delta_*+o(1))|n|}>0.
\]

    Put $ k_0=k_- $. Multiplying $ U_d $ on the right by
$\bigl(\begin{smallmatrix}0&-1\\1&0\end{smallmatrix}\bigr)
\in\mathrm{SL}(2,\R)$ if necessary, assume
    $ \norm{\mathbf U_{k_0}^+}\le\norm{\mathbf U_{k_0}^-} $. The real-axis bound in \eqref{eq:beta-zero-budgets} also gives, for every $ k\in\Z $,
\begin{equation}\label{eq:beta-zero-real-coefficients}
 |\widehat{(\bar u_\pm^d(0))}_k|
 \le\norm{\bar u_\pm^d(0,\cdot)}_{L^2(\T)}
                              \le \eh^{\delta_*|n|}.
\end{equation}

    From \eqref{eq:beta-zero-real-coefficients} and \eqref{eq:beta-zero-fourier-recurrence}, we estimate the difference of determinants:
\[
 |\det\mathbf U_k-\det\mathbf U_{k+1}|
          \le
 \eh^{[\pi r-2\pi h(E)-C\delta_*+O(\delta_*)+o(1)]|n|-2\pi r|k|}.
\]
    Since $ \det\mathbf U_k\to0 $ at both ends, sum towards $ +\infty $ if $ k_0\ge0 $ and towards $ -\infty $ if $ k_0<0 $.
\begin{equation}\label{eq:beta-zero-wronskian-return}
 \begin{aligned}
 |\det\mathbf U_{k_0}|
 \le \eh^{[\pi r-2\pi h(E)-C\delta_*+O(\delta_*)+o(1)]|n|}
             \frac{\eh^{-2\pi r|k_0|}}{1-\eh^{-2\pi r}}
\le
 \eh^{[\pi r-2\pi h(E)-C\delta_*+O(\delta_*)+o(1)]|n|-2\pi r|k_0|}.
 \end{aligned}
\end{equation}
    For $ k=k_0 $, decompose
$\mathbf U_{k_0}^+
 =\gamma_{k_0}\mathbf U_{k_0}^-+
                    \mathcal V_{k_0}$
    with $ \langle \mathcal V_{k_0},\mathbf U_{k_0}^-\rangle=0 $. From the lower bound and determinant bound \eqref{eq:beta-zero-wronskian-return}:
\begin{equation}\label{eq:beta-zero-initial}
 \begin{aligned}
 |\gamma_{k_0}|\le1,\quad
 \norm{\mathcal V_{k_0}}=
       \frac{|\det\mathbf U_{k_0}|}{\norm{\mathbf U_{k_0}^-}}
 \le
 \eh^{[\pi r-2\pi h(E)-C\delta_*+O(\delta_*)+o(1)]|n|-2\pi r|k_0|}.
 \end{aligned}
\end{equation}
    Put $ \gamma_0=\gamma_{k_0} $ and keep this coefficient fixed:
\[
 \mathcal V_k=\mathbf U_k^+-\gamma_0\mathbf U_k^-.
\]
    Put $ e_k=\mathbb A(k\alpha+\widehat\rho_0)\mathcal V_k-\mathcal V_{k+1} $. By the discrete variation of constants formula,
\[
 \begin{aligned}
 \mathcal V_k&=\mathbb A_{k-k_0}(\widehat\rho_0+k_0\alpha)\mathcal V_{k_0}+
 \begin{cases}
 -\displaystyle\sum_{\ell=k_0}^{k-1}
      \mathbb A_{k-\ell-1}(\widehat\rho_0+(\ell+1)\alpha)e_\ell,
                                      &k\ge k_0,\\[3pt]
 \displaystyle\sum_{\ell=k}^{k_0-1}
      \mathbb A_{k-\ell-1}(\widehat\rho_0+(\ell+1)\alpha)e_\ell,
                                      &k\le k_0.
 \end{cases}
 \end{aligned}
\]
    Using \eqref{eq:beta-zero-initial} and Lemma~\ref{lem:uniform-growth},
\[
 \begin{aligned}
 \norm{\mathbb A_{k-k_0}(\widehat\rho_0+k_0\alpha)\mathcal V_{k_0}}\le
 \eh^{[\pi r-2\pi h(E)-C\delta_*+O(\delta_*)+o(1)]|n|}
           \eh^{(L(E)+o(1))|k-k_0|-2\pi r|k_0|}.
 \end{aligned}
\]
    For $ |k|,|k_0|\le J $,
\[
 \begin{aligned}
 (L(E)+o(1))|k-k_0|-2\pi r|k_0|
 &\le2\pi r|k|+(L(E)-2\pi r)|k-k_0|+o(1)|n|\\
 &\le2\pi r|k|+2(L(E)-2\pi r)J+o(1)|n|.
 \end{aligned}
\]
    Here $ |k-k_0|\le2J=O(|n|) $ and $ L(E)-2\pi r>0 $. Using \eqref{eq:beta-zero-fourier-recurrence}, $ |\gamma_0|\le1 $, and Lemma~\ref{lem:uniform-growth}, we obtain for each forcing term
\[
 \begin{aligned}
 &\norm{\mathbb A_{k-\ell-1}(\widehat\rho_0+(\ell+1)\alpha)e_\ell}\\
 &\quad\le
 \eh^{[\pi r-2\pi h(E)-C\delta_*+O(\delta_*)+o(1)]|n|}
 \eh^{(L(E)+o(1))|k-\ell-1|-2\pi r|\ell|}\\
 &\quad\le
 \eh^{[\pi r-2\pi h(E)-C\delta_*+O(\delta_*)+o(1)]|n|}
 \eh^{2\pi r|k|+2(L(E)-2\pi r)J}.
 \end{aligned}
\]
    Here we have used $ |\ell|\le J $ and $ |k-\ell-1|\le|k-\ell|+1 $, absorbing the contribution of the extra step into $ o(1)|n| $. There are at most $ 2J $ forcing terms. Adding the above estimates and the estimate for the initial term, we obtain for $ |k|\le J $,
\[
 \norm{\mathcal V_k}\le
 \eh^{[\pi r-2\pi h(E)-C\delta_*+O(\delta_*)+o(1)]|n|}
 \eh^{2\pi r|k|+2(L(E)-2\pi r)J},
\]
    where we have absorbed $ \ln(2J+1)=o(|n|) $ into the error term.

    By Fourier inversion, we obtain
\begin{equation}\label{eq:beta-zero-spatial}
 \begin{aligned}
 &\norm{\bar u_+^d(0,\cdot)-\gamma_0\bar u_-^d(0,\cdot)}_0
 =\norm{u_+^d(0,\cdot)-\gamma_0u_-^d(0,\cdot)}_0\\
 &\quad\le
 \sum_{|k|\le J}\norm{\mathcal V_k}
 +\sum_{|k|>J}\left(\norm{\mathbf U_k^+}
                    +|\gamma_0|\norm{\mathbf U_k^-}\right)\\
 &\quad\le
 \eh^{[\pi r-2\pi h(E)-C\delta_*+O(\delta_*)+o(1)]|n|
          +2(L(E)-2\pi r)J}
 \sum_{|k|\le J}\eh^{2\pi r|k|}+2\eh^{(\pi r+\delta_*+o(1))|n|}
                   \sum_{|k|>J}\eh^{-2\pi r|k|}\\
 &\quad\le
 \eh^{[\pi r-2\pi h(E)-C\delta_*+O(\delta_*)+o(1)]|n|
          +(2L(E)-2\pi r)J}
 +\eh^{(\pi r+\delta_*+o(1))|n|-2\pi rJ}.
 \end{aligned}
\end{equation}

    For the first term in \eqref{eq:beta-zero-spatial}, using $ L(E)=2\pi h(E) $ and $ J-|n|/2=O(\delta_*)|n| $,
\[
 \begin{aligned}
 &[\pi r-2\pi h(E)-C\delta_*+O(\delta_*)+o(1)]|n|
                         +(2L(E)-2\pi r)J\\
 &=\underbrace{(\pi r-2\pi h(E))|n|+(L(E)-\pi r)|n|}
                         _{(L(E)-2\pi h(E))|n|=0} +(2L(E)-2\pi r)(J-|n|/2)
                    +[-C\delta_*+O(\delta_*)+o(1)]|n|\\
 &\le[-C\delta_*+O(\delta_*)+o(1)]|n|.
 \end{aligned}
\]
    Taking $C$ in \eqref{eq:beta-zero-defect} sufficiently large makes this at most $ [-2\delta_*+o(1)]|n| $. By the choice of $J$, the second term also satisfies
\[
 \eh^{(\pi r+\delta_*+o(1))|n|-2\pi rJ}
 \le\eh^{[-2\delta_*+o(1)]|n|}.
\]
    Consequently, \eqref{eq:beta-zero-spatial} gives
\(
 \norm{u_+^d(0,\cdot)-\gamma_0u_-^d(0,\cdot)}_0
 \le\eh^{[-2\delta_*+o(1)]|n|}
\).

    Finally, using the symplectic form invariance:
\[
 -1=\psi_d(u_+^d(\cdot,x),u_-^d(\cdot,x))
   =\psi_d(u_+^d(\cdot,x)-\gamma_0u_-^d(\cdot,x),u_-^d(\cdot,x)).
\]
    Repeating the argument from \cite[Lemma 7.5]{LXZ} with $ u_+^d $ replaced by $ u_+^d-\gamma_0u_-^d $, we conclude that:
\[
 \norm{u_+^d(0,\cdot)-\gamma_0u_-^d(0,\cdot)}_0
 \ge \eh^{-(\delta_*+o(1))|n|},
\]
    which contradicts the previous upper bound. This completes the proof.
\end{proof}

\section{An example with nonzero phase drift}
\label{app:phase-drift}

Let $ \alpha\in\mathrm{DC}_1 $. We noticed that the model considered by Cai and Yu \cite{CaiYu}
might give an example with nonzero phase drift. The potential is
\[
 v(x)=\frac{2\lambda\cos 2\pi x+2\mu\sin 2\pi x}{1-b\cos 2\pi x},
\]
where $ 0<b<1 $, $ \lambda\in\R $ and $ \mu>0 $. Let
\[
 a_E=\lambda+\frac b2 E+\ii\mu,\qquad
 W_E=a_E+\sqrt{a_E^2-b^2},\qquad
 s(E)=\frac1{2\pi}\arg W_E.
\]
Here we take the square root with positive imaginary part and $ 0<\arg W_E<\pi $.
We will show that for any $ E\in\Sigma_{v,\alpha} $ with $ L(E)>0 $,
\begin{equation}\label{eq:explicit-phase-drift}
 2(\sigma_E-s(E))\in\Gamma_\alpha.
\end{equation}

Note that $ W_E+b^2/W_E=2a_E $. Taking imaginary parts, we get
$ (1-b^2/|W_E|^2)\Im W_E=2\mu $. Thus $ |W_E|>b $.
By \cite{CaiYu}, for any $ E\in\Sigma_{v,\alpha} $, we have
\[
 L(E)=\max\left\{0,\ln\frac{|W_E|}{1+\sqrt{1-b^2}}\right\}.
\]
For example, if $ b=1/2 $, $ \lambda=0 $ and $ \mu=2 $, then $ \Im W_E>4 $
and hence $ L(E)>0 $ on the whole spectrum.

Now fix $ E\in\Sigma_{v,\alpha} $ with $ L(E)>0 $.
Since $ B_E(x)=(1-b\cos 2\pi x)S_E^v(x) $ is a trigonometric polynomial of degree one,
$ L(\alpha,B_E(\cdot+\ii y)) $ is convex in $ y $ and is bounded above by $ 2\pi |y|+O(1) $.
For $ y $ small, it is equal to $ L_y(E)+\int_\T\ln(1-b\cos 2\pi x)\dd x $.
Thus the acceleration is at most one. Since $ E\in\Sigma_{v,\alpha} $ and $ L(E)>0 $,
by \cite{AvilaGlobal} the acceleration is positive. Hence $ E $ is Type~I.

Now we calculate $ \sigma_E $. Let $ q_E(x)=a_E-b\cos 2\pi x $.
Let $ u $ be any column of $ U^E(x,\cdot) $ and let $ g=(L_{v,\alpha,x}-E)u $.
By the proof of Lemma~\ref{lem:center-representation}, we have $ g=0 $.
From $ g_k-\frac b2(g_{k+1}+g_{k-1})=0 $ we get
\[
 \overline{q_E(y+\alpha)}u_{k+1}+(2\cos 2\pi y-E)u_k+q_E(y-\alpha)u_{k-1}=0,
 \qquad y=x+k\alpha.
\]
Denote by $ F_k(x) $ the determinant of the matrix with rows $ U^E(x,k) $ and $ U^E(x,k-1) $.
If $ F_0(x)=0 $, then by the above equation the two columns of $ U^E(x,\cdot) $
are linearly dependent, which contradicts \eqref{eq:intrinsic-center-kernel}.
By the shift identity in the proof of Lemma~\ref{lem:center-representation} and the above equation, we have
\[
 \ee^{4\pi\ii\rho^E(x)}F_0(x+\alpha)
 =F_1(x)=\frac{q_E(x-\alpha)}{\overline{q_E(x+\alpha)}}F_0(x).
\]
Write $ F_0(x)/|F_0(x)|=\ee^{2\pi\ii(mx+f(x))} $, where $ m\in\Z $ and $ f $ is continuous and $1$-periodic.
Taking arguments and integrating over $ \T $, we get
\[
 2\sigma_E\equiv\frac1\pi\int_\T\arg q_E(x)\dd x-m\alpha\pmod{\Z},
\]
where $ 0<\arg q_E(x)<\pi $. Note that
\[
 q_E(x)=\frac{W_E}{2}
 \left(1-\frac b{W_E}\ee^{2\pi\ii x}\right)
 \left(1-\frac b{W_E}\ee^{-2\pi\ii x}\right).
\]
Since $ |b/W_E|<1 $, we can expand $ \ln(1-(b/W_E)\ee^{\pm2\pi\ii x}) $
in a power series. Integrating term by term, we get
\[
 \int_\T\arg q_E(x)\dd x=\arg W_E=2\pi s(E).
\]
This gives \eqref{eq:explicit-phase-drift}.

By a direct calculation, we get
\[
 s'(E)=\frac b{4\pi}\Im\frac1{\sqrt{a_E^2-b^2}}
 =-\frac{b\mu}{4\pi}\int_\T\frac{\dd x}{|q_E(x)|^2}<0.
\]
If we can take $ \sigma_E=0 $, then $ 2s(E)\in\Gamma_\alpha $.
Thus there are at most countably many such $ E\in\Sigma_{v,\alpha}^{1,+} $.

\begin{corollary}\label{cor:phase-drift-dimension}
For any $ \theta\in\T $, the set
\[
 \Sigma_{v,\alpha}^{1,+}\setminus\mathcal A_\theta
 =\{E\in\Sigma_{v,\alpha}^{1,+}:\delta(\alpha,\theta-s(E))\geq L(E)\}
\]
has Hausdorff dimension zero.\footnote{Note that this does not imply that $ \Sigma_{v,\alpha}^{1,+}\setminus\mathcal A_\theta $ has zero spectral measure.}
\end{corollary}

\begin{proof}
By \eqref{eq:explicit-phase-drift}, we have
$ \delta(\alpha,\theta-\sigma_E)=\delta(\alpha,\theta-s(E)) $.
Since $ L(E)>0 $ on $ \Sigma_{v,\alpha}^{1,+} $, we only need to show that for any integer $ j\geq1 $,
\[
 \{E\in\Sigma_{v,\alpha}:\delta(\alpha,\theta-s(E))>1/j\}
\]
has Hausdorff dimension zero. For any $ E $ in the above set, we have
\[
 \distT{2\theta-2s(E)-k\alpha}<\ee^{-|k|/j}
\]
for infinitely many $ k\in\Z $.
Let $ I $ be a compact interval containing $ \Sigma_{v,\alpha} $.
Since $ 0<2s(E)<1 $ and $ \inf_{E\in I}|s'(E)|>0 $, for any $ k $ with $ |k| $ large,
the set of $ E\in I $ satisfying the above inequality can be covered by at most two intervals
of length $ C\ee^{-|k|/j} $. The result follows since
$ \sum_{k\in\Z}\ee^{-p|k|/j}<\infty $ for any $ p>0 $.
\end{proof}

\subsection*{Acknowledgements}

QZ would like to thank Artur Avila for useful discussions on arithmetic rigidity.  XL would like to thank Svetlana Jitomirskaya for a useful discussion on quantization conditions.  XL also thanks Maciej Zworski for his microlocal analysis
course at UC Berkeley, whose treatment of elliptic regularity inspired
the extension of the rigidity argument from $L^2$ Bloch solutions to
distributions. XL also thanks Wencai Liu for his talk on \cite{LiuDoubledGordon},
which prompted him to revisit phase resonance from the perspective of
reflection symmetry.

\subsection*{AI statement}
All the main ideas in this paper came from the authors. Actually, there is only one new idea. The research history \cite{GYZ,LYZExact,LWYZCenter,LXZ,LiSubcriticalDry} provides a traceable account of the development of
our results. 

The first version of this paper appeared in October 2026.
Svetlana Jitomirskaya drew our attention to the connection
between our results and the quantization conditions in
\cite{SimonMaryland,JLMaryland}. This observation led us to
reformulate our distributional extension of
\cite[Proposition~9.1]{LWYZCenter} as a quantization criterion
and to derive Theorem~\ref{thm:ids-quantization}.
Rapha\"el Krikorian suggested extending the dynamical rigidity
approach beyond the Type~I regime. His question led to the
localization criterion in Theorem~\ref{thm:ae-localization}.

Following the announcement of Cao, Shi and Zhang
\cite{CSZNonperturbative}, two rounds of discussion with
GPT-6.3 Astra suggested that their method could also be used
to verify the nondegeneracy condition
\eqref{eq:ae-center-nondegeneracy}.
In view of the announcements \cite{CSZNonperturbative,GJNonperturbative}, we decided  to stop here unless we have a fundamentally new understanding of the problem. The resulting AI-generated
note is available upon request.

A generative LLM was used to assist with editing, preparing a figure,
and reviewing proof arguments, parameter choices, and estimates. 
Following proof strategies we had already determined, the model
helped write out standard arguments and straightforward adaptations
of existing proofs. This included drafts of the proofs of
Corollary~\ref{cor:dual-center-good} and
Theorem~\ref{thm:sharp-reducibility}(1) 
and part of the proof of Proposition~\ref{prop:beta-zero}.
We take full responsibility for the content of this paper,
including the correctness of its arguments and the accuracy of its references.

\end{document}